\documentclass[10pt,a4paper]{amsart}
\usepackage[T1]{fontenc}
\usepackage{lmodern}
\usepackage[hmargin=28mm,vmargin=25mm]{geometry}
\usepackage{amsmath,amssymb,mathtools}
\usepackage{xcolor}
\usepackage[hidelinks]{hyperref}
\newtheorem{theorem}{Theorem}[section]
\newtheorem{proposition}[theorem]{Proposition}
\newtheorem{lemma}[theorem]{Lemma}
\newtheorem{corollary}[theorem]{Corollary}
\theoremstyle{remark}
\newtheorem{remark}[theorem]{Remark}
\newcommand{\Hcal}{\mathcal H}
\newcommand{\J}{\mathcal J}
\newcommand{\Ocal}{\mathcal O}
\newcommand{\B}{\mathcal B}

\newcommand{\red}{\mathrm{red}}
\newcommand{\good}{\mathrm{good}}
\newcommand{\Span}{\operatorname{span}}
\newcommand{\Spin}{\operatorname{Spin}}
\newcommand{\Hom}{\operatorname{Hom}}
\newcommand{\rk}{\operatorname{rk}}
\newcommand{\id}{\mathrm{id}}

\newcommand{\mult}{\operatorname{mult}}
\title[Spinor measures and the geometry of odd moduli]{Spinor measures and the geometry of odd moduli}
\author[M. Corr\^ea]{Mauricio Corr\^ea}
\address{Department of Mathematics, University of Bari Aldo Moro, Via Edoardo Orabona 4, 70125 Bari, Italy}
\email{mauricio.barros@uniba.it}
\author[R. Donagi]{Ron Donagi}
\address{Departments of Mathematics and Physics, University of Pennsylvania,\newline 209 South 33rd Street, Philadelphia, PA 19104, USA}
\email{donagi@upenn.edu}
\author[S. Noja]{Simone Noja}
\address{Department of Mathematics, University of Bari Aldo Moro, Via Edoardo Orabona 4, 70125 Bari, Italy}
\email{simone.noja@uniba.it}
\date{}
\hypersetup{pdftitle={Spinor Measures and the Geometry of Odd Moduli},pdfauthor={Mauricio Correa, Ron Donagi and Simone Noja}}
\theoremstyle{plain}
\newtheorem{maintheorem}{Theorem}

\numberwithin{equation}{section}
\newcommand{\unnumberedheading}[1]{%
  \begingroup\renewcommand{\addcontentsline}[3]{}%
  \section*{#1}\endgroup}
\begin{document}
\begin{abstract}
We study how the geometry of odd moduli governs the structure of the spinor-valued measure on supermoduli spaces with Ramond punctures. By relating infinitesimal periods to multiplication of sections on spin curves, we determine the charge sectors that occur and their generic orders of vanishing in the odd directions. We also identify the obstruction to spin invariance of the balanced sector. A Lagrangian presentation of the derived period complex establishes the Ward identities for arbitrary Ramond counts, including components with empty good locus. The geometry of the cohomology jump locus is captured by an intrinsic Pfaffian ideal whose tenth power defines the vanishing scheme of the measure. We obtain refined vanishing estimates and prove that, in the absence of Ramond punctures, the measure vanishes identically for opposite spin parities in every genus.
\end{abstract}
\maketitle
\setcounter{tocdepth}{1}
\begingroup
\color{blue}
\tableofcontents
\endgroup

\section{Introduction}
The second author's recent construction of a spinor-valued measure on the full homology-matching cover uses paired perfect complexes and, on the good locus, the top exterior tensor of a maximal isotropic residue bundle \cite[Theorem 1.1 and Propositions 8.1 and 8.6]{D}. Its $\Spin(10)$-invariance holds globally for equal Ramond counts and on components with dense joint good locus otherwise \cite[Section 13]{D}. It builds on the super Riemann bilinear relations \cite{W} and joint work of the second author with Ott on the bad locus \cite{DO23} and scalar measure extension near the diagonal for $g,r\geq2$ \cite[Theorem 7.2]{DO24}. Ott has since constructed a family of invariant measures for equal counts $r\geq2$ without NS punctures, via the super Mumford isomorphism and Hartogs extension \cite{Ott26}. Here we relate the odd orders of non-balanced charges, invisible on the reduction but entering the Ward identities, to multiplication on spin curves.

Let $\mathfrak M=\mathfrak M_{g,n,2r}$ be the moduli superstack of smooth super Riemann surfaces of genus $g$ with $n$ Neveu--Schwarz and $2r$ Ramond punctures, where $2g-2+n+2r>0$. Let $\mathcal H$ be the homology-matching cover of $\mathfrak M\times\mathfrak M^c$ with the orientation convention of \cite[(2.7)]{D}. The reduced Hodge pairing is perfect throughout $\mathcal H$ by \cite[Lemma 2.1]{D}. A reduced chiral curve is given by a smooth marked curve $C$ and a twisted spin structure, that is, a line bundle $L$ with an isomorphism $L^2\simeq K_C(D_R)$, where $D_R$ is the reduced divisor of Ramond points \cite[Section 2]{DO23}. By Riemann--Roch, $\chi(L)=r$. Denote by $\Hcal^\good$ the open locus where $H^1(C_a,L_a)=0$ on both chiral curves, $a=L,R$. For $r>0$ it is dense by \cite[Sections 5.1 and 5.6]{W} and \cite{DO23}; see also \cite[Sections 4 and 6]{DO24} and \cite[Section 4.7]{D}.

In the presence of Ramond punctures, the measure decomposes according to the total exterior degrees of its spinor coefficients. We use the coefficients defined by the ordered Berezinian sections in \cite[Sections 5--7, in particular Remark 6.2]{D}, and the charge weights of its (4.18). Thus the measure is
\begin{equation}\label{eq:measure}
 \widehat\mu=\sum_{q=0}^{10r}i^{q-s}\mu_q,\qquad s=5r,
\end{equation}
where $\mu_q$ is the sum over pairs of quotient profiles of charge $q$. The component $\mu_s$ is called balanced; by \cite[Proposition 9.1]{D}, all other components vanish on the bosonic reduction.

Write $\B_q$ for the bundle in which $\mu_q$ takes values, including the canonical and NS insertion factors. The ideals generated by odd functions on the two chiral spaces pull back to ideals $\J_L,\J_R$ on $\Hcal$. Their sum is the nilpotent ideal defining the reduction. Their products and associated quotients are denoted by
\[
 I_{a,b}=\J_L^a\J_R^b,\qquad G_{a,b}=I_{a,b}/(I_{a+1,b}+I_{a,b+1}).
\]
In a product superchart, $G_{a,b}$ is the exterior bidegree $(a,b)$ of the two odd conormal bundles. For a section in $I_{a,b}\B_q$ we call its image in $G_{a,b}\otimes\B_q|_{\red}$ its initial class of bidegree $(a,b)$. For unequal Ramond counts $2r_L,2r_R$, the notation $\Hcal$ refers to the corresponding matching cover with independently specified chiral label types. We use the relative charge convention of \cite[Section 13]{D}: the quotient charges satisfy $q_L-5r_L=q_R-5r_R=\delta$. We denote this sector and its coefficient bundle by $\mu_\delta^{\mathrm{rel}}$ and $\B_\delta^{\mathrm{rel}}$ (for equal counts, $\mu_\delta^{\mathrm{rel}}=\mu_{5r+\delta}$).

\begin{maintheorem}\label{thm:support}
Suppose $r>0$. Put $d=|q-5r|$ and
\[
 D(g,r)=\begin{cases}
 0,&g=0,\\
 \min\{5r,gr,2g-2+r\},&g\geq1.
 \end{cases}
\]
Then $\mu_q\in\J_L^d\J_R^d\B_q$. Moreover, $\mu_q$ vanishes identically for $d>D(g,r)$, whereas for $d\leq D(g,r)$ its initial class of bidegree $(d,d)$ is nonzero on a dense open subset of $\Hcal_{\red}$. Thus the charge support is the interval of integers from $5r-D(g,r)$ to $5r+D(g,r)$, and the filtration bound is generically sharp throughout this interval. For unequal positive Ramond counts the corresponding support is $|\delta|\leq D(g,\min(r_L,r_R))$, with generic initial bidegree $(|\delta|,|\delta|)$ and the same filtration estimate.
\end{maintheorem}

In a local hyperbolic frame the maximal isotropic bundle of \cite[Proposition 8.1]{D} has mixed residue block
\[
 T=\gamma B_L^t(\Omega_L-\Omega_R)^{-1}B_R,\qquad \gamma=(2\pi i)^{-1},
\]
where $\Omega_a,B_a$ are the even and odd ordinary period blocks in $A$-normalised frames. On the good locus the two charge ideals at distance $d$ are the ideal of order-$d$ minors of $T\otimes\id_W$, with $W$ the conjugate target polarisation (Proposition~\ref{prop:ideal}). Since the entries of $T$ lie in $I_{1,1}$, the minors give the filtration bound. On the good same-spin conjugate diagonal, the initial classes are nonzero precisely when some subspace $U\subset H^0(C,K_C)$ of dimension at most five gives a multiplication map
\[
 U\otimes H^0(C,L)\longrightarrow H^0(C,K_CL)
\]
has rank at least $d$ (Theorem~\ref{thm:rank}). The computation of the generic charge support thus reduces to the following multiplication theorem.

\begin{maintheorem}\label{thm:multgeneral}
Let $(C,D_R,L)$ be a general smooth curve of genus $g\geq1$ with a twisted spin structure $L^2\simeq K_C(D_R)$, where $D_R$ is reduced of degree $2r>0$. Then $h^1(L)=0$ and, for every $1\leq k\leq g$ and a general $k$-dimensional subspace $U\subset H^0(K_C)$, the map
\[
 U\otimes H^0(L)\longrightarrow H^0(K_C L)
\]
has rank $\min\{kr,2g-2+r\}$.
\end{maintheorem}

We specialise to hyperelliptic curves for the complete canonical system and to bielliptic curves for proper subsystems. In the latter case, a symmetric pairing with nontrivial two-torsion discriminant gives a semistable direct image of the spin bundle; maximal rank follows using a semistable evaluation kernel. The hyperelliptic construction need not suffice for proper subsystems: Proposition~\ref{prop:hyper} gives rank $13$ rather than the generic rank $15$ when $(g,r)=(7,3)$ and $k=5$.

The coefficient ideals also govern the spin invariance of the balanced projection. For a section $\sigma$ of a locally free sheaf, denote by $\mathcal I(\sigma)$ the ideal generated by its coefficients in a local frame. Let $\mathcal W_s$ be the ideal generated by the coefficients of $X\cdot\mu_s$ as $X$ varies in the spacetime Lie algebra.

\begin{maintheorem}\label{thm:wardgeneral}
If $r>0$, the coefficient ideals satisfy on all of $\Hcal$
\[
 \mathcal W_s=\mathcal I(\mu_{s+2})=\mathcal I(\mu_{s-2}).
\]
On $\Hcal^\good$ this common ideal is $\mathfrak D_1(T)^2$, where $\mathfrak D_1(T)$ is the ideal generated by the entries of the mixed residue matrix. For arbitrary $r\geq0$ in the stable range, the balanced projection satisfies the full Ward identities on $\Hcal$ precisely when $r=0$, or $g=0$, or $(g,r)=(1,1)$. In every other case its Ward obstruction has a nonzero initial class of bidegree $(2,2)$ at every good reduced pair.
\end{maintheorem}

The quartic obstruction in \cite[Section 10]{D} thus persists in higher genus and, for $g=1$, whenever $r\geq2$. The global ideal identity follows from \cite[Theorem 8.7]{D} and the creation and contraction operators in middle degree. In genus one all charge ideals are products of powers of the chiral odd ideals (Corollary~\ref{cor:ellipticideals}).

To estimate the vanishing along the spin cohomology jump locus, we use the paired perfect complex of \cite[Sections 4--5]{D}. We allow also different Ramond counts, including the case in which one of the counts is zero.

\begin{maintheorem}\label{thm:jump}
Let $f:S\to\Hcal$ be a map from a complex supermanifold to the homology-matching cover, with equal or unequal Ramond counts. Suppose that on $S_{\red}$ the spin cohomology satisfies $h^1(C_a,L_a)\geq k_a$ for $a=L,R$, where $k_a\geq0$. If $\J_S$ is the odd ideal of $S$, then
\[
 f^*\mu_\delta^{\mathrm{rel}}\in
 \J_S^{10(k_L+k_R)+2|\delta|}\,f^*\B_\delta^{\mathrm{rel}}.
\]
Here $\B_\delta^{\mathrm{rel}}$ is the coefficient bundle of the sector, including the scalar line factors.
\end{maintheorem}

This applies to purely odd families on the bad locus. In the unramified case it gives orders at least ten for one odd spin structure and twenty for two, as announced in \cite[Section 11.1]{D} and attributed there to this joint work. The measure itself vanishes in low genus even for two odd spin structures (Corollary~\ref{cor:odd}).

For a description valid also on the bad locus we use the derived periods. Let $E_a$ be the bundle of Ramond residues on side $a$, and let $W$ be the conjugate five-dimensional target polarisation. Let $P_a$ be the complex of relative closed forms with its top ordinary cohomology removed by the connecting morphism of the Poincar\'e sequence (Proposition~\ref{prop:derivedperiod}), and let $\mathbb K$ be the homotopy fibre of $p_L-p_R:P_L\oplus P_R\to H$. It carries the residue map to $\Pi(E_L\oplus E_R)$.

\begin{maintheorem}\label{thm:reconstruct}
For all Ramond counts $r_L,r_R\geq0$, the matched period complex $\mathbb K$ admits locally a presentation $[\Pi A\xrightarrow{\Pi d}\Pi B]$, where $A$ is maximal isotropic in an auxiliary quadratic bundle $U\oplus E_L\oplus E_R$, $B=U/J'$ for a maximal isotropic subbundle $J'\subset U$, and $(d,w)$ is induced by projection. Writing $b=\rk B$ and $h=r_L+r_R$, its determinant tensor in $\det B\otimes(\det A)^{-1}\otimes\bigwedge^h(E_L\oplus E_R)$ is
\[
 \mathcal P=\operatorname{pr}_{b,h}\bigl(\bigwedge^{b+h}(d\oplus w)\bigr),
\]
where the projection selects exterior degree $b$ in $B$. The completed spinor measure is obtained from the corresponding tensor for $(d,w)\otimes1_W$ by graded complementary exterior duality on the left and a common scalar-line isomorphism, with the duality specified in Section~\ref{sec:derived}. In particular, its coefficient ideals are given by minors of this presentation on the entire matching cover, and the measure and its parity summands satisfy the full $\Spin(10)$ Ward identities there.
\end{maintheorem}

Theorem~\ref{thm:reconstruct} settles the Ward identities left open in \cite[Section 13]{D} for one unramified odd spin structure and one ramified curve. Opposite relative charges have equal coefficient ideals globally (Corollary~\ref{cor:globalreflection}). The derived presentation also determines the zero scheme.

\begin{maintheorem}\label{thm:pfaffian}
For arbitrary Ramond counts there is an intrinsic coherent Pfaffian ideal $\mathfrak p$ on $\Hcal$ such that
\[
 \mathcal I(\widehat\mu)=\mathfrak p^{10},\qquad
 V(\mathfrak p)_{\red}=\{h^1(L_L)+h^1(L_R)>0\}.
\]
\end{maintheorem}

Proposition~\ref{prop:jumpnormal} gives the local generators and proves their independence of the presentation. Compare the reduced vanishing in \cite[Proposition 7.4]{DO24}. The resulting bounds improve when the minimum total jump is odd (Corollary~\ref{cor:uniformpf}); the local normal form gives identically vanishing measure for opposite unramified spin parities (Corollary~\ref{cor:parity}).

\section{The period-matched residue bundle}
Fix a five-dimensional target polarisation $V$. A quotient profile $\mathbf j=(j_1,\ldots,j_{2r})$ specifies quotients $V\twoheadrightarrow Q_i$ of ranks $j_i$ at the Ramond points, of total charge $J(\mathbf j)=\sum_i j_i$. On a split fibre the corresponding odd matter bundle is the elementary modification of $L\otimes V$ with quotient $\bigoplus_i L_{p_i}\otimes Q_i$; its Euler characteristic is $5r-J(\mathbf j)$ (\cite[Proposition 3.4]{D}). The resulting determinant sections are regular and assemble into spinor tensors by \cite[Theorem 5.5 and Proposition 7.2]{D}; for the underlying chiral residue evaluation sequence, see \cite[(16)]{DO24}.

For each chiral family ($a=L,R$), let $E_a=\bigoplus_i\ell_{a,i}$ be its Ramond residue bundle, where $\ell_{a,i}$ is the sign line whose fibre at a split point is $L_{a,p_i}$. The twisted spin isomorphism induces a quadratic trivialisation of each sign line by taking residues at the Ramond point; their direct sum gives a non-degenerate symmetric form $q_a$ on $E_a$. We distinguish this form from the graded-skew form $\widetilde q_a$ on $\Pi E_a$: with right coefficients on homogeneous basis vectors, we take
\begin{equation}\label{eq:parityform}
 \widetilde q_a(\Pi e,\Pi f)=-q_a(e,f),\qquad
 \widetilde q_a(xc,y)=(-1)^{|c||y|}\widetilde q_a(x,y)c
\end{equation}
for homogeneous vectors and scalars; also $\widetilde q_a(x,yc)=\widetilde q_a(x,y)c$. The form is the even graded bilinear extension of the negative residue matrix in the odd basis. We identify $(\Pi E_a)^\vee$ with $\Pi(E_a^\vee)$ using dual basis functionals taking value $+1$ on their corresponding basis vectors. In particular, the quadratic identification in the odd basis has matrix $-q_a$, not $q_a$. Relative differentiation has intrinsic parity zero and form degree one. The ordinary intersection form $\sigma$ includes the factor $(2\pi i)^{-1}$. With these conventions the raw left bilinear identity is $\sigma(p_L\xi,p_L\xi')=\widetilde q_L(w_L^{\rm raw}\xi,w_L^{\rm raw}\xi')$; the transported raw right identity has the opposite sign. The local residue calculation is given in Lemma~\ref{lem:meromorphic}. The two ordinary cohomology bundles are identified by the homology matching and denoted by $H$. On $\Hcal^\good$ the bundle $Z_a$ of relative closed forms has rank $g|r$. Write $p_a:Z_a\to H$ for the ordinary periods and $w_a:Z_a\to\Pi E_a$ for the Ramond residues, with the phase convention $w_L=w_L^{\rm raw}$, $w_R=iw_R^{\rm raw}$ of \cite[(4.14)--(4.17)]{D}. Recall that the image of the kernel of $p_L-p_R$ under $(w_L,w_R)$, after reversing parity, is a maximal isotropic bundle
\[
 K\subset E_L\oplus E_R
\]
for the difference form $q_L\oplus(-q_R)$, by \cite[Proposition 8.1]{D}. On the reduction it is $U_L\oplus U_R$, where $U_a$ is the rank-$r$ image of $H^0(C_a,L_a)$ under residue evaluation (\cite[(16) and Theorem 3.3]{DO24}). Put $W=\overline V\simeq V^\vee$, using the Hermitian identification as in \cite[Section 8]{D}, and put $X_a=E_a\otimes W$. The inclusion of $K\otimes W$ determines its top exterior tensor
\begin{equation}\label{eq:F}
 F\in\det(K\otimes W)^\vee\otimes\bigwedge^{10r}(X_L\oplus X_R).
\end{equation}
Graded complementary exterior duality on the left and a scalar-line isomorphism independent of $q$ send the component of $F$ of bidegree $(10r-q,q)$ to $i^{q-s}\mu_q$. Here and below the duality uses $-q_L$ in the identification of the left residue line with its dual. Compared with the positive quadratic identification in \cite[(8.17)]{D}, it introduces, after normalising the common scalar in the balanced sector, the factor $(-1)^{q-s}$. The determinant calculation in Section~\ref{sec:derived} proves the comparison directly, with the ordered coefficient lines of \cite[Remark 6.2]{D}. Both maps are even isomorphisms and preserve the two odd filtrations.

Choose a common real flat symplectic frame of $H$. By Hodge positivity on each chiral curve, the ordinary $A$-periods restrict to isomorphisms on both reduced spaces of even forms. The $A$-period map on each $Z_a$ is split surjective and its kernel $N_a$ is purely odd of rank $r$. The residue map embeds $\Pi N_a$ as a maximal isotropic subbundle of $E_a$: injectivity on the reduction follows from $H^1(L)=0$, and isotropy follows from the bilinear relations, since the ordinary $A$-periods of $N_a$ vanish. Choose a hyperbolic basis $e_{a,1},\ldots,e_{a,r},f_{a,1},\ldots,f_{a,r}$ of $E_a$ with the $e$'s spanning this subbundle. The bases can be chosen over the respective chiral charts, without reference to the other factor.

Choose lifts of the $A$-normalised even forms. By adding multiples of the odd forms, their residue components in the span of the $e$'s can be removed. The bilinear identity of \cite{W}, with the explicit graded form \eqref{eq:parityform}, then gives
\begin{equation}\label{eq:periods}
 p_a(u_a,\nu_a)=\begin{pmatrix}u_a\\\Omega_a u_a+B_a\nu_a\end{pmatrix},\qquad
 w_a(u_a,\nu_a)=e_a\nu_a+\gamma f_a B_a^t u_a,\qquad \gamma=(2\pi i)^{-1}.
\end{equation}
Here $B_a$ is the actual ordinary $B$-period block and $q_a(e_{a,j},f_{a,k})=\delta_{jk}$. Take the common symplectic basis with intersection $\langle A_I,B_J\rangle=\delta_{IJ}$, where $A_I,B_J$ here denote the period-coordinate vectors. In the mixed relation pair the $I$-th even lift first with the $j$-th odd generator: the ordinary pairing divided by $2\pi i$ is $(2\pi i)^{-1}(B_a)_{Ij}$. In the displayed row notation coefficients act on the right of homogeneous basis vectors. On $\Pi E_a$ the complementary basis vector is odd, so by \eqref{eq:parityform} the mixed pairing is $\widetilde q_a((\Pi f_{a,j})c,\Pi e_{a,k})=c\delta_{jk}$ for odd $c$. Hence the mixed relation gives $c=\gamma(B_a)_{Ij}$, proving the transpose block with its scalar. On the right the transported raw identity has the opposite sign, $\sigma=-\widetilde q_R(w_R^{\rm raw},w_R^{\rm raw})$; multiplying both residue arguments by $i$ gives the same mixed relation as on the left. Thus in the phase-adjusted hyperbolic frame the right formula is also \eqref{eq:periods}; in the raw frame its residue is $-i$ times this formula. The even-even relation gives $\Omega_a^t=\Omega_a$, since the complementary residues pair to zero. Compare \cite[(10.1)]{D}; here the scalar and its sign refer to the right-coefficient convention \eqref{eq:parityform} and to the actual ordinary $B$-periods. Both matrices $B_a$ depend only on their own chiral charts.

Matching ordinary periods gives $u_L=u_R=u$ and, with $\Delta=\Omega_L-\Omega_R$,
\[
 u=\Delta^{-1}(B_R\nu_R-B_L\nu_L).
\]
The matrix $\Delta$ is invertible by \cite[Lemma 2.1]{D}. Thus the graph of $K$, relative to the $e$- and $f$-subbundles, is given by
\begin{equation}\label{eq:graph}
 \begin{split}
 x_L&=e_L\nu_L+f_L(-\gamma B_L^t\Delta^{-1}B_L\nu_L+T\nu_R),\\
 x_R&=e_R\nu_R+f_R(T^t\nu_L+\gamma B_R^t\Delta^{-1}B_R\nu_R),\\
 T&=\gamma B_L^t\Delta^{-1}B_R.
 \end{split}
\end{equation}
The transpose relation follows from symmetry of $\Delta^{-1}$ and anticommutation of the odd entries; the two diagonal blocks are alternating and the off-diagonal blocks are transposes, as required by the difference form. In particular the diagonal blocks vanish when $r=1$. The entries of the off-diagonal blocks lie in the product of the ideals generated by the entries of $B_L$ and $B_R$, respectively, and hence in $I_{1,1}$.

\section{The charge ideals and their initial classes}\label{sec:charge}
Let $\mathfrak D_d(M)$ denote the ideal generated by the minors of order $d$ of an even matrix $M$, with $\mathfrak D_0(M)=\Ocal$. For a section of a locally free sheaf its coefficient ideal means the image of evaluation by the dual sheaf; it is independent of the choice of frames.

\begin{proposition}\label{prop:ideal}
On $\Hcal^\good$ the coefficient ideals of $\mu_{s+d}$ and $\mu_{s-d}$ coincide. In the normal form \eqref{eq:graph}, both are equal to
\begin{equation}\label{eq:ideal}
 \mathfrak D_d(T\otimes\id_W),\qquad 0\leq d\leq s.
\end{equation}
The ideals form a descending chain in $d$. For $0\leq d\leq\min\{5,s\}$ the ideal is $\mathfrak D_1(T)^d$.
\end{proposition}
\begin{proof}
The diagonal graph blocks in \eqref{eq:graph} can be incorporated into the two chiral basis groups. Replace the $e_L$-basis by $e_L-\gamma f_LB_L^t\Delta^{-1}B_L$ and the $e_R$-basis by $e_R+\gamma f_RB_R^t\Delta^{-1}B_R$. Together with the unchanged $f$-bases these are bases of the two residue spaces, since the changes of frame are triangular with identity diagonal. Tensor with $W$. Relative to the resulting bases, write $a_1,\ldots,a_s$ and $b_1,\ldots,b_s$ for the two lifted $e$-groups and $a'_1,\ldots,a'_s$ and $b'_1,\ldots,b'_s$ for their complements. Put $M=T\otimes\id_W$. The generators of $K\otimes W$ are
\[
 a_i+\sum_j(M^t)_{ji}b'_j,\qquad b_i+\sum_j M_{ji}a'_j.
\]
Choose $u$ replacements from the first group and $v$ from the second. The coefficient of any given resulting exterior monomial is, up to its ordering sign, a product of an order-$u$ minor of $M^t$ and an order-$v$ minor of $M$. Indeed, the omitted $a$- and $b$-indices and the added complementary indices specify the row and column sets; the permutations of the added factors give the respective determinants. Its charge is $s+u-v$.

If $u-v=d\geq0$, then $u\geq d$, and the coefficient belongs to $\mathfrak D_d(M)$ by Laplace expansion. Conversely, taking $u=d$ and $v=0$ exhibits each order-$d$ minor of $M^t$ as a coefficient, with sign. If $u-v=-d$, the same reasoning uses $u=0$ and $v=d$. The exterior monomial determines the counts and index sets uniquely. The scalar-line comparison and complementary duality preserve coefficient ideals, being invertible. This proves \eqref{eq:ideal}. The inclusion $\mathfrak D_{d+1}(M)\subset\mathfrak D_d(M)$ is again Laplace expansion.

Every order-$d$ minor belongs to $\mathfrak D_1(T)^d$. Conversely, for $d\leq5$, choose $d$ different target indices. Any prescribed product of $d$ entries of $T$ occurs as the determinant of a submatrix of $M$ obtained by taking one row and one column at each of these target indices. This submatrix is diagonal, with the prescribed entries on the diagonal. This gives the reverse inclusion.
\end{proof}

In particular, after any base change into the good locus, the two charge tensors at equal distance from the balanced sector vanish simultaneously. By density and regularity, on each component of $\Hcal$ the charges whose sections do not vanish identically form an interval symmetric about $s$; the balanced section is nonzero at every good reduced pair by \cite[Proposition 9.2]{D}.

Let $U_a$ now denote the reduced residue subbundle and $\overline E_a=E_a|_{\red}/U_a$. Write $T_{1,1}$ for the class of $T$ in $G_{1,1}$. In the frame of \eqref{eq:graph} the two initial mixed maps, with the target $W$ suppressed, are
\begin{equation}\label{eq:beta}
 \begin{split}
 \beta_{L\leftarrow R}:U_R&\longrightarrow \overline E_L\otimes G_{1,1},\qquad \beta_{L\leftarrow R}=\gamma B_L^{(1)t}\Delta_0^{-1}B_R^{(1)},\\
 \beta_{R\leftarrow L}:U_L&\longrightarrow \overline E_R\otimes G_{1,1},\qquad \beta_{R\leftarrow L}=T_{1,1}^t.
 \end{split}
\end{equation}
The superscript $(1)$ denotes the linear part in the odd ideal of the relevant side. These are the mixed normal components of $K$ along $U_L\oplus U_R$. The tangent space of the residue Grassmannian at this direct sum is $\Hom(U_L\oplus U_R,\overline E_L\oplus\overline E_R)$. Its mixed summands are intrinsic to the chiral decomposition. Changing the lifts or complements within either chiral residue bundle changes the graph by chiral changes of frame; their terms of positive odd degree cannot affect the mixed block in $G_{1,1}$, since this block already belongs to $I_{1,1}$. The diagonal blocks have no mixed component in this quotient. The two maps therefore glue on the reduced good locus. The associated bigraded algebra $\bigoplus_{a,b}G_{a,b}$ is the exterior algebra of the direct sum of the two odd conormal bundles, with its natural bidegree. In particular the elements of $G_{1,1}$ are even and commute.

Set $A=U_L\otimes W$ and $D=U_R\otimes W$, and use local frames of their lifts, each of rank $s$. By Proposition~\ref{prop:ideal} every coefficient of the sector at distance $d$ belongs to $I_{d,d}$ on the good locus: the entries of $T$ lie in $I_{1,1}$, and a minor of order $d$ is a sum of products of $d$ such entries.

To extend it across the bad locus, take a local product superchart with independent left and right odd coordinates and a frame of $\B_q$. A section lies in $I_{d,d}\B_q$ precisely when every coefficient of a monomial of left degree less than $d$ or right degree less than $d$ vanishes. Such coefficients are ordinary holomorphic functions in the even coordinates. By \cite[Theorem 5.5]{D} they are holomorphic throughout the chart, and they vanish on the dense reduced good locus for $r>0$. The identity theorem proves that they vanish everywhere. This proves the filtration estimate on $\Hcal$.

\begin{proposition}\label{prop:initial}
For $1\leq d\leq s$, the initial class of the charge $s+d$ is obtained from the reduced top wedge of $A\oplus D$ by replacing exactly $d$ of the $A$-factors with their images under $\beta_{R\leftarrow L}\otimes\id_W$. The class for $s-d$ is obtained by replacing exactly $d$ of the $D$-factors with their images under $\beta_{L\leftarrow R}\otimes\id_W$. The exterior signs are those of the ordered top wedge, and the resulting tensors are compared with $\mu_{s\pm d}$ by the reduced scalar-line isomorphism and complementary duality with the graded dual convention of Section~\ref{sec:derived}, with the phase in \eqref{eq:measure}.

In particular, the initial class at a good reduced pair is nonzero if and only if the exterior power of order $d$ of the indicated mixed map tensored with $W$ is nonzero over the bigraded exterior algebra of the odd conormal directions at that pair.
\end{proposition}
\begin{proof}
In bidegree $(d,d)$, a term with more than $d$ mixed choices is zero. With $u$ and $v$ the replacement counts of Proposition~\ref{prop:ideal}, charge $s+d$ requires $u-v=d$ and $u+v=d$, so $u=d$, $v=0$. All other factors can be replaced by their reductions, since any correction to those factors has positive odd degree on at least one side. In particular, neither diagonal graph block contributes. Each mixed factor can be replaced by its initial $(1,1)$ part. The argument for $q=s-d$ is the same, exchanging the two sides.

For $q=s+d$, let $a_1,\ldots,a_s$ and $b_1,\ldots,b_s$ be bases of $A$ and $D$. If $c_j$ is the image of $a_j$ under the indicated mixed map, the required tensor before the line comparison is
\begin{equation}\label{eq:replace}
 \sum_{|I|=d} a_1^{I}\wedge\cdots\wedge a_s^{I}\wedge b_1\wedge\cdots\wedge b_s,
 \qquad a_j^{I}=\begin{cases}c_j&j\in I,\\a_j&j\notin I.\end{cases}
\end{equation}
The images $c_j$ can be lifted arbitrarily from $\overline E_R\otimes W$ to $E_R\otimes W$: adding a vector in $D$ does not change this wedge. Formula \eqref{eq:replace}, tensored with the dual determinant frame, is independent of the basis. In the decomposition by the remaining $A$-factors and the added complementary right factors, its coefficients are precisely the $d\times d$ minors of the mixed matrix. Distinct choices of remaining $A$-factors and complementary right factors belong to distinct exterior basis components, so no cancellation between different minors is possible. The reduced scalar-line isomorphism and complementary duality preserve their joint vanishing.
\end{proof}

\begin{corollary}\label{cor:support}
If $r>0$, the charge-$q$ component vanishes for $d>gr$. If $g\geq1$, it also vanishes for $d>2g-2+r$, independently of the number of NS punctures. In genus zero all non-balanced sectors vanish.
\end{corollary}
\begin{proof}
In \eqref{eq:graph} a mixed choice contributes one entry of $B_L$ and one entry of $B_R$. More than $gr$ such factors contain a repeated odd entry on each side, after moving all even factors and reordering the odd factors with their signs. Every odd entry squares to zero. Thus all the relevant wedge coefficients vanish when $d>gr$. The case $g=0$ follows directly from period matching with $H=0$; for the geometry of the genus-zero supermoduli stack with $2r\geq4$ Ramond points, see \cite[Theorem 7.25 and Corollary 7.28]{OV}. For $g\geq1$, forgetting the NS punctures has stable target when $r>0$. By \cite[Section 11.2]{D}, the residue and matter constructions are pulled back, with the NS factors accounted for by the punctured Mumford isomorphism. On the chiral space without NS punctures the odd dimension is $2g-2+r$, so its odd ideal has zero $(2g-1+r)$-th power. The filtration estimate yields the second bound, which is preserved by pullback. Holomorphicity extends the first bound from the good locus, as above.
\end{proof}

\section{Infinitesimal ordinary periods and nonvanishing}
We next relate \eqref{eq:beta} to the infinitesimal geometry of the spin curve. On the chiral space without NS punctures the odd tangent space at a reduced curve is $H^1(C,L^{-1})$ \cite[Section 4.2]{Wnotes}. Its dual is $H^0(C,K_CL)$ by Serre duality. For each $s_0\in H^0(C,L)$, the first variation of the ordinary $B$-periods of its $A$-normalised odd form is, up to the fixed nonzero normalisation, the map
\begin{equation}\label{eq:cup}
 H^1(C,L^{-1})\longrightarrow H^1(C,\Ocal_C),\qquad \chi\longmapsto\chi s_0.
\end{equation}
In normalised period frames, if $\omega_1,\ldots,\omega_g$ are the ordinary holomorphic differentials and $s_1,\ldots,s_r$ are the sections corresponding to the reduced residue basis, then
\begin{equation}\label{eq:DP}
 (B^{(1)})_{I j}(\chi)=c\langle\chi,\omega_I s_j\rangle,\qquad c\ne0.
\end{equation}
The pairing on the right is the Serre duality pairing. This is the first-order mixed-period formula of D'Hoker and Phong \cite[Section 3.7, (3.46)]{DP}, in the normalisations of \cite[Section 10.3, (10.8)--(10.9)]{D}. It holds for an arbitrary basis of the $r$ odd forms, since changing the basis changes the corresponding columns by the same linear transformation.

The cup product also follows from the relative Poincar\'e sequence. On a split chart an odd closed form associated to $s_0$ has primitive the odd function corresponding to $s_0$ in $\Pi L$. Represent an odd first-order deformation by a \v{C}ech cocycle of odd superconformal vector fields, whose restriction to the reduced curve is the cocycle $\chi$ with values in $L^{-1}$. Choose local primitives of a lift of the closed form over the first-order odd base. On overlaps their differences are relatively constant and represent the ordinary period class. To first order, the change in the original primitive under a gluing vector field, restricted to the reduced curve, is the contraction $\chi s_0$, up to the common sign of the \v{C}ech convention; changes of local primitives contribute coboundaries of functions. Thus the image of the first-order ordinary period class in $H^1(C,\Ocal_C)$ is the class of $\chi s_0$. This image is independent of adding an even holomorphic form times the odd parameter, since the ordinary Hodge subspace is the kernel of $H^1(C,\mathbb C)\to H^1(C,\Ocal_C)$. The $A$-normalisation chooses the representative in the complementary $B$-period space. Pairing it with the normalised holomorphic differentials gives \eqref{eq:DP}, with a fixed nonzero factor accounting for the period convention. The condition $H^1(L)=0$ ensures that the odd form lifts by \cite[Section 4.7]{D}. With NS punctures the calculation is pulled back from the space without NS punctures whenever the forgetful target is stable; the odd tangent map is surjective by $H^1(L^{-1}(-D_{\rm NS}))\twoheadrightarrow H^1(L^{-1})$.

For any nonzero section $s_0$, multiplication by $s_0$ defines an injection $H^0(C,K_C)\hookrightarrow H^0(C,K_C L)$. Hence \eqref{eq:cup} is surjective. In particular every single column of $B^{(1)}$ corresponding to a nonzero $s_j$ has $g$ independent entries as linear forms on the odd tangent space.

We shall use the following elementary calculation with odd variables. Let $b_1,\ldots,b_g$ and $c_1,\ldots,c_g$ be independent odd linear forms on the two sides, and $M$ an invertible complex $g\times g$ matrix. Then
\begin{equation}\label{eq:powers}
 \left(\sum_{I,J}b_I M_{IJ}c_J\right)^d
 =(-1)^{d(d-1)/2}d!\sum_{|P|=|Q|=d}\det M_{P,Q}\,b_P c_Q,
\end{equation}
where the multi-indices are increasing and products are in the displayed order. Indeed, moving all the $c$'s past the subsequent $b$'s produces the sign $(-1)^{d(d-1)/2}$; antisymmetrising the remaining two lists produces the determinant and the factor $d!$. For $0\leq d\leq g$ the expression is nonzero, since an invertible matrix has a nonzero minor of each such order. It vanishes for $d>g$.

\begin{proposition}\label{prop:sharp}
For $r>0$ and $1\leq d\leq\min\{g,5\}$ the initial classes of the two charges $s+d$ and $s-d$ are nonzero at every good reduced pair.
\end{proposition}
\begin{proof}
Fix indices $i,j$ of nonzero sections on the two sides, and consider the scalar entry $\tau=(T_{1,1})_{ij}$. By \eqref{eq:DP} each of the two columns of $B^{(1)}$ used to form it consists of $g$ independent linear forms. By \eqref{eq:powers}, with $M=\gamma\Delta_0^{-1}$, the power $\tau^d$ is nonzero for $d\leq g$.

The mixed matrix after tensoring with $W$ is $T_{1,1}\otimes\id_W$, or its transpose on the residue indices. Choose $d$ distinct target basis vectors, and restrict the rows and columns to these target indices and the fixed residue entry. The resulting $d\times d$ submatrix is diagonal with entries $\tau$. Its determinant is $\tau^d$, nonzero if $d\leq\min\{g,5\}$. The criterion of Proposition~\ref{prop:initial} gives the claim for both signs. At $d=0$, the top wedge of the reduced direct sum is nonzero; the same line comparison gives the nonzero balanced class (cf. \cite[Proposition 9.2]{D}).
\end{proof}

\section{Two Ramond punctures and genus one}
\begin{theorem}\label{thm:exact}
Suppose $r>0$. In either of the following cases the indicated sectors vanish identically if $d$ exceeds the stated bound, and for $d$ within the bound their initial class of bidegree $(d,d)$ is nonzero at every good reduced pair:
\begin{enumerate}
\item $r=1$: the bound is $d\leq\min\{g,5\}$;
\item $g=1$: the bound is $d\leq r$.
\end{enumerate}
In particular, in both cases the filtration estimate in Theorem~\ref{thm:support} is sharp for every sector which is not identically zero.
\end{theorem}

\subsection{Two Ramond punctures}
For $r=1$, the diagonal blocks of \eqref{eq:graph} vanish since $B_a^t\Delta^{-1}B_a=0$. Write $t=\gamma B_L^t\Delta^{-1}B_R$. The graph is the normal form $K_t=\Span\{e+tf',e'+tf\}$ of \cite[(10.3)]{D}, with $t=\gamma t_D$ when $t_D$ denotes the expression in ordinary-period blocks in its (10.2). In fixed raw and phase-adjusted right residue frames, $B_R^{\rm norm}=-iB_R^{\rm raw}$ as in \cite[Section 10.1]{D}; the phase and the scalar $\gamma$ are distinct. By Proposition~\ref{prop:ideal}, the coefficient ideal of either charge $5\pm d$ is exactly $(t^d)$ for $0\leq d\leq5$. On any base carrying this normal form, the two sectors therefore vanish precisely when $t^d=0$.

Since $t$ uses only the $g$ odd entries of either $B$-column, $t^{g+1}=0$ identically. Its class in $G_{d,d}$ is the expression in \eqref{eq:powers} with $M=\gamma\Delta_0^{-1}$, and is nonzero at every good reduced pair for $d\leq g$. Thus all sectors with $d\leq\min(g,5)$ have exact initial bidegree $(d,d)$, while the others vanish. Holomorphicity and density give their global vanishing. This proves Theorem~\ref{thm:exact}(1). The genus-zero case has $t=0$.

\subsection{Genus one with arbitrary Ramond divisor}
Assume $g=1$, $r>0$. The good locus is all of the reduced space, since $\deg L=r>0$. A nonzero holomorphic differential $\omega$ trivialises $K_C$. Multiplication by $\omega$ is an isomorphism $H^0(C,L)\simeq H^0(C,K_C L)$. Consequently \eqref{eq:DP} shows that the $r$ entries of the single row of $B^{(1)}$ are independent on the odd tangent space of the chiral moduli without NS punctures. Write them $b_i$ and $c_j$ on the left and right, respectively, absorbing the nonzero normalisations into the coordinates. Then
\[
 (T_{1,1})_{ij}=\gamma\Delta_0^{-1}b_i c_j,
\]
where $\Delta_0$ is now a nonzero scalar. For increasing index sets $P,Q$ of size $d\leq r$, the corresponding minor is
\begin{equation}\label{eq:genusone}
 \det (T_{1,1})_{P,Q}=(-1)^{d(d-1)/2}d!\,\gamma^d\Delta_0^{-d} b_P c_Q\ne0.
\end{equation}
To verify the formula, expand the determinant and move all the $c$'s to the right. The sign of the permutation of the $c$'s cancels the determinant sign, so each of the $d!$ terms is the same. Thus the odd factors yield nonzero minors even though the mixed matrix is a product of a column and a row.

Using just one target basis vector, \eqref{eq:genusone} is a minor of the mixed map tensored with $W$. Proposition~\ref{prop:initial} proves nonvanishing for each $d\leq r$, in both directions. Corollary~\ref{cor:support} gives the upper bound $d\leq r$. This proves Theorem~\ref{thm:exact}(2). In fact the full coefficient ideals can be determined in this case.

\begin{corollary}\label{cor:ellipticideals}
In genus one, for $r>0$ and without NS punctures, one has on the entire matching cover
\[
 \mathcal I(\mu_{5r+d})=\mathcal I(\mu_{5r-d})=\J_L^d\J_R^d,
 \qquad 0\leq d\leq r.
\]
With NS punctures the corresponding equality holds with the ideals pulled back from the spaces without NS markings.
\end{corollary}
\begin{proof}
Write $b_i,c_j$ for the entries of the full odd blocks of the ordinary period maps. The isomorphism of odd conormals above and Nakayama's lemma imply that they generate $\J_L,\J_R$ on the respective charts without NS punctures. The calculation of \eqref{eq:genusone}, applied to the full matrix $T$, gives the minors $(-1)^{d(d-1)/2}d!\gamma^d\Delta^{-d}b_Pc_Q$. Since $\Delta$ is an even unit, these generate $\J_L^d\J_R^d$. They are minors of $T\otimes\id_W$, and every minor of order $d$ of that matrix lies in this product ideal. Proposition~\ref{prop:ideal} proves the equality. The statement with NS markings follows from \cite[Section 11.2]{D}.
\end{proof}

For instance, with four Ramond punctures the product $T_{11}T_{22}=-\gamma^2\Delta^{-2}b_1b_2c_1c_2$ is nonzero in bidegree $(2,2)$. By Theorem~\ref{thm:wardgeneral}, it belongs to the ideal of the balanced Ward obstruction, and the entire obstruction ideal is $\J_L^2\J_R^2$ (with the same pullback convention for NS markings).

\begin{remark}
For $g=1$ and $r=1$ the only possible charges are $4,5,6$, in agreement with \cite[Section 11.2]{D}. For $r=1$, $g=2$ the support is $3\leq q\leq7$, and for $g\geq5$ all charges between $0$ and $10$ occur. For $g=1$ and general $r$ the support is $4r\leq q\leq6r$.
\end{remark}

\section{Multiplication of spin sections and initial charge classes}
For a good reduced spin curve $(C,L)$ define
\begin{equation}\label{eq:rankinv}
 R_5(C,L)=\max_{\substack{U\subset H^0(K_C)\\\dim U\leq5}}
 \rk\bigl(U\otimes H^0(L)\xrightarrow{\mult}H^0(K_C L)\bigr).
\end{equation}
\begin{theorem}\label{thm:rank}
Suppose $r>0$. At a good reduced pair $(C,L),(\overline C,\overline L)$ with the natural homology matching, the initial classes of both charges $s\pm d$ are nonzero precisely for $0\leq d\leq R_5(C,L)$. At an arbitrary good reduced pair, nonvanishing of either initial class requires both $d\leq R_5(C_L,L_L)$ and $d\leq R_5(C_R,L_R)$.
\end{theorem}

The proof rests on a determinant identity for arrays of odd linear forms. Let $P_L,P_R$ be complex vector spaces, and let $\ell_{\alpha i}\in P_L$, $m_{\alpha j}\in P_R$ be two rectangular arrays of linear forms, where $1\leq\alpha\leq h$, $1\leq i\leq s_L$ and $1\leq j\leq s_R$. In the exterior algebra of $P_L\oplus P_R$ set
\[
 Z_{ij}=\sum_{\alpha=1}^h\ell_{\alpha i}m_{\alpha j}.
\]
The entries of $Z$ are even. For an increasing $d$-tuple $I$ of column indices put
\begin{equation}\label{eq:poly}
 P_I(x)=\bigwedge_{i\in I}\left(\sum_{\alpha=1}^h x_\alpha\ell_{\alpha i}\right)
 =\sum_{|\mathbf n|=d}x^{\mathbf n}p_{I,\mathbf n},
\end{equation}
where the $x_\alpha$ are commuting indeterminates, $\mathbf n=(n_1,\ldots,n_h)$ and $p_{I,\mathbf n}\in\bigwedge^d P_L$. Define $Q_J(x)$ and $q_{J,\mathbf n}$ in the same way from the right array.
\begin{lemma}\label{lem:gram}
Under the identification of bidegree $(d,d)$ with $\bigwedge^d P_L\otimes\bigwedge^d P_R$ (left factors first),
\begin{equation}\label{eq:gram}
 \det Z_{I,J}=(-1)^{d(d-1)/2}\sum_{|\mathbf n|=d}\mathbf n!\,p_{I,\mathbf n}\otimes q_{J,\mathbf n},
\end{equation}
where $\mathbf n!=\prod_\alpha n_\alpha!$. If the two arrays are conjugate, the minors of order $d$ are not all zero if and only if some $P_I(x)$ is not identically zero. More generally, if a subarray of the right columns is obtained from the conjugate left array by an injection $\iota:\overline{P_L}\hookrightarrow P_R$, the minors using those columns are not all zero whenever some $P_I(x)$ is not identically zero.
\end{lemma}
\begin{proof}
Write $I=(i_1,\ldots,i_d)$ and $J=(j_1,\ldots,j_d)$. After moving the right factors past the left ones, the determinant expansion is the common sign $(-1)^{d(d-1)/2}$ times
\[
 \sum_{\alpha_1,\ldots,\alpha_d}\sum_{\sigma\in S_d}
 (\ell_{\alpha_1 i_1}\wedge\cdots\wedge\ell_{\alpha_d i_d})
 \otimes(m_{\alpha_{\sigma^{-1}(1)}j_1}\wedge\cdots\wedge m_{\alpha_{\sigma^{-1}(d)}j_d}).
\]
Here the sign from reordering the right factors cancels the sign of $\sigma$. For a fixed left list with multiplicities $\mathbf n$, every right list with these multiplicities occurs exactly $\mathbf n!$ times, the order of the stabiliser of the list in $S_d$. Summing first over the right lists and then over the left lists gives precisely the two polynomial coefficients in \eqref{eq:gram}.

In the conjugate case the principal minor, with $J=I$, is, up to its common sign, the sum of tensors $\mathbf n!\,p_{I,\mathbf n}\otimes\overline{p_{I,\mathbf n}}$. If one coefficient is nonzero, choose a linear functional on $\bigwedge^d P_L$ not vanishing on it. Applying the functional and its conjugate gives a strictly positive sum of squares. Thus the minor is nonzero. The converse follows from the same formula for arbitrary $I,J$. In the last assertion, choose the corresponding right columns. The tensor for that minor is the image of the conjugate tensor under $1\otimes\bigwedge^d\iota$, which is injective.
\end{proof}

\begin{proof}[Proof of Theorem~\ref{thm:rank}]
If $g=0$, the rank in \eqref{eq:rankinv} is zero, and only the balanced charge occurs, by Corollary~\ref{cor:support}. We may therefore assume $g\geq1$. At a good reduced pair, Serre duality identifies the odd conormal space on each chiral factor without NS punctures with $P_a=H^0(K_{C_a}L_a)$. The linear entries of $B_a^{(1)}$ are the products $\omega_{a,I}s_{a,j}$ in \eqref{eq:DP}, up to the fixed nonzero normalisation. The map on odd conormals induced by forgetting NS punctures is injective, so it is enough to work without NS markings. After tensoring with the target identity, the array of linear forms has rows indexed by $(I,\alpha)$, $1\leq I\leq g$, $1\leq\alpha\leq5$, and columns indexed by $(j,\beta)$, $1\leq j\leq r$, $1\leq\beta\leq5$. Its entry is $\delta_{\alpha\beta}\omega_{a,I}s_{a,j}$. Contracting the rows against commuting variables $x_{I,\alpha}$ yields, as the columns, the products
\begin{equation}\label{eq:products}
 \omega_\beta(x)s_{a,j},\qquad \omega_\beta(x)=\sum_I x_{I,\beta}\omega_{a,I}.
\end{equation}
As $x$ varies, the five differentials are arbitrary. Consequently, some polynomial \eqref{eq:poly} of order $d$ is nonzero precisely when multiplication by some subspace of dimension at most five has rank at least $d$.

At an arbitrary good pair the matrix $\Delta_0^{-1}\otimes\id_W$ in the middle of the product can be absorbed into an invertible change of row indices of one array. The vanishing of all the polynomials \eqref{eq:poly} is unaffected by an invertible change of their commuting variables. Formula \eqref{eq:gram} then proves the necessary rank condition on both sides.

At a same-spin conjugate pair choose conjugate spin and residue frames and a common real symplectic marking. In the period convention of \cite[Section 10.1]{D}, $\Omega_{R,0}=\overline{\Omega_{L,0}}$ and the right linear mixed periods are the conjugates of the left ones up to the fixed nonzero residue phase (the scalar depends on the residue frames). Thus $\Delta_0^{-1}=(2i\,\operatorname{Im}\Omega_{L,0})^{-1}$ is a nonzero scalar times a real positive definite symmetric matrix. Using the real positive square root of $(\operatorname{Im}\Omega_{L,0})^{-1}$ to transform both row arrays gives the conjugate case of Lemma~\ref{lem:gram}, up to a nonzero scalar. By Proposition~\ref{prop:initial}, the initial charge tensors are nonzero exactly when a minor of the indicated order is nonzero. The preceding multiplication description now proves the assertion. For $d=0$ use the nonzero reduced top wedge.
\end{proof}

On the same-spin conjugate diagonal one also has
\[
 R_5(C,L)\geq r+\min\{g,5\}-1\qquad(g\geq1).
\]
Indeed, put $k=\min\{g,5\}$ and choose a $k$-plane of canonical differentials. At any smooth point of $C$, bases of this plane and of $H^0(L)$ can be chosen with strictly increasing vanishing orders $a_1<\cdots<a_k$ and $b_1<\cdots<b_r$, respectively. The products with orders $a_1+b_1,\ldots,a_k+b_1,a_k+b_2,\ldots,a_k+b_r$ are linearly independent. Theorem~\ref{thm:rank} consequently gives nonzero initial classes up to this bound at every good conjugate pair.

\section{Charge support in arbitrary genus}
We construct good spin curves at which multiplication by canonical differentials has maximal rank. Hyperelliptic curves suffice for the complete canonical system; bielliptic curves give the result for its proper subsystems. For a proper subsystem the two hyperelliptic summands may have incompatible rank bounds.

\begin{lemma}\label{lem:p1}
Let $h\geq0$, $p\geq1$ and $1\leq k\leq h+1$. For a general $k$-dimensional subspace $U\subset H^0(\mathbb P^1,\Ocal(h))$, the multiplication map
\[
 U\otimes H^0(\mathbb P^1,\Ocal(p-1))\longrightarrow H^0(\mathbb P^1,\Ocal(h+p-1))
\]
has rank $\min\{kp,h+p\}$.
\end{lemma}
\begin{proof}
Use monomials in an affine coordinate, with exponents between $0$ and $h$. Choosing the monomials with exponents $e_1<\cdots<e_k$ gives a multiplication image with exponents in the union of the intervals $[e_j,e_j+p-1]$. If $(k-1)p\leq h$, choose $e_j=(j-1)p$ and the intervals are disjoint. Otherwise choose $e_1=0$, $e_k=h$, with all gaps between $1$ and $p$ (possible since $k-1\leq h<(k-1)p$). The intervals then cover every exponent from $0$ to $h+p-1$. The case $k=1$ follows from injectivity of multiplication by a nonzero section. Openness of maximal rank on the Grassmannian gives the conclusion.
\end{proof}

\begin{proposition}\label{prop:hyper}
For $g\geq2$ and $r\geq2$ there exists a good spin curve with $2r$ distinct Ramond punctures for which, writing $k=\min\{g,5\}$, $p=\lceil r/2\rceil$ and $q'=\lfloor r/2\rfloor$, one has
\begin{equation}\label{eq:hyperrank}
 R_5(C,L)=\min\{kp,g+p-1\}+\min\{kq',g+q'-1\}.
\end{equation}
\end{proposition}
\begin{proof}
Take a smooth hyperelliptic double cover $\pi:C\to\mathbb P^1$ of genus $g$, with $H=\pi^*\Ocal(1)$. Its canonical bundle is $H^{g-1}$. Choose $b=g+1$ if $r$ is even and $b=g$ if $r$ is odd, and let $A$ be the sum of $b$ distinct ramification points. Set
\[
 a=(g-1+r-b)/2,\qquad L=H^a(A).
\]
Since twice a ramification point is a fibre divisor, $L^2=H^{g-1+r}$. Choose $D_R$ to be the inverse image of $r$ distinct nonbranch points of $\mathbb P^1$. Then $D_R$ is reduced of degree $2r$ and $L^2\simeq K_C(D_R)$.

The involution decomposes $\pi_*\Ocal_C$ as $\Ocal\oplus\Ocal(-g-1)$. Allowing a simple pole at a ramification point leaves the invariant summand unchanged and twists the anti-invariant summand by its branch point: in a local coordinate $z$ with base coordinate $z^2$, the odd generator $z$ is replaced by $z^{-1}$. Hence
\[
 \pi_*L\simeq\Ocal(a)\oplus\Ocal(a+b-g-1)
 \simeq\Ocal(p-1)\oplus\Ocal(q'-1).
\]
In particular $h^1(L)=0$ and $h^0(L)=p+q'=r$. Every canonical differential is a pullback, as a section of $H^{g-1}$, of a section of $\Ocal(g-1)$: the other summand of its pushforward is $\Ocal(-2)$ and has no sections. The multiplication map for a subspace $U$ of canonical differentials therefore splits into the two multiplication maps of Lemma~\ref{lem:p1}, with $h=g-1$ and $p,q'$ respectively. On the irreducible Grassmannian of $k$-planes, both maximal-rank conditions hold on nonempty open subsets, so they hold simultaneously for a general $U$. The upper bound for either summand is the smaller of its source and target dimensions, proving equality in \eqref{eq:hyperrank}.
\end{proof}

\subsection{The bielliptic construction}
For a proper subsystem of the canonical series we use kernel bundles on elliptic curves, as in \cite[Propositions 1.3--1.4]{AFO}. We prescribe the square of the twisting line bundle and choose the two-torsion determinant class of its orthogonal direct image to be nontrivial.

\begin{lemma}\label{lem:spinpush}
Let $f:C\to E$ be a smooth branched double cover of an elliptic curve, with $f_*\Ocal_C=\Ocal_E\oplus\delta^{-1}$ and $\deg\delta=g-1>0$. For any line bundle $N$ of degree $r>0$ on $E$, there is a line bundle $L$ on $C$ satisfying
\[
 L^2\simeq f^*(\delta\otimes N),\qquad
 F:=f_*L\text{ semistable},\qquad \deg F=r.
\]
If $r$ is odd, $F$ is stable. In either case $H^1(C,L)=0$.
\end{lemma}
\begin{proof}
Choose a square root of $f^*(\delta\otimes N)$; this is possible because the degree is even and multiplication by two on the Jacobian of $C$ is surjective. The projection formula and finite flat duality give
\[
 F^\vee\simeq f_*(L^{-1}\otimes\omega_{C/E})
 \simeq f_*(L\otimes f^*N^{-1})=F\otimes N^{-1}.
\]
The isomorphism comes from a non-degenerate symmetric pairing $F\otimes F\to N$: multiplication of sections of $L$ gives a section of $\omega_{C/E}\otimes f^*N$, and the relative duality trace yields a section of $N$. Equivalently, project $f_*L^2=(\delta\otimes N)\oplus N$ onto its second summand. In a local double-cover algebra with basis $1,t$ and $t^2=b$, the functional taking the $t$-coefficient pairs $1$ with $t$, so the pairing is non-degenerate also at a branch point. It follows that
\[
 \varepsilon(L):=\det F\otimes N^{-1}
 =\operatorname{Nm}_f(L)\otimes(\delta\otimes N)^{-1}
 \in\operatorname{Pic}^0(E)[2].
\]
Here we use the determinant formula for the norm and $\det f_*\Ocal_C=\delta^{-1}$.

We may arrange that $\varepsilon(L)$ is nontrivial. Indeed, $f^*:\operatorname{Pic}^0(E)\to\operatorname{Pic}^0(C)$ is injective: if $P$ is nontrivial of degree zero, then
\[
 H^0(C,f^*P)=H^0(E,P)\oplus H^0(E,P\otimes\delta^{-1})=0.
\]
The norm and pullback are adjoint for the perfect Weil pairings on the two-torsion of the Jacobians. Consequently the annihilator of the image of the norm on two-torsion is the kernel of pullback on two-torsion, which is zero. The norm on two-torsion is therefore surjective. Twisting $L$ by a two-torsion line bundle on $C$ changes $\varepsilon(L)$ by its norm, without changing the prescribed square.

Suppose a saturated line subbundle $M\subset F$ had degree greater than $r/2$. The pairing restricted to $M$ would be zero, since $H^0(E,N\otimes M^{-2})=0$. Perfectness would then identify $F/M$ with $M^\vee\otimes N$: the map $F\to M^\vee\otimes N$ is surjective and its kernel is $M$. Taking determinants would give $\det F\simeq N$, contrary to the choice of $\varepsilon(L)$. Thus $F$ is semistable, and it is stable if $r$ is odd. Riemann--Roch gives $\deg F=\chi(C,L)=r$. Since $F$ is semistable of positive degree on an elliptic curve, $H^1(E,F)=0$ by Serre duality. As $f$ is finite this gives $H^1(C,L)=0$.
\end{proof}

\begin{lemma}\label{lem:ellkernel}
Let $E$ be an elliptic curve, $\delta$ a line bundle of degree $b$, and $2\leq k\leq b$. There is a base-point-free $k$-dimensional subspace $U\subset H^0(E,\delta)$ for which the kernel bundle $M_U$ in
\[
 0\longrightarrow M_U\longrightarrow U\otimes\Ocal_E\longrightarrow\delta\longrightarrow0
\]
is semistable. It can be chosen so that $M_U\otimes F$ is semistable for every semistable bundle $F$ on $E$.
\end{lemma}
\begin{proof}
By \cite[Proposition 1.3]{AFO}, the evaluation kernel of a general $k$-dimensional subspace of $H^0(E,\delta)$ is semistable for $2\leq k\leq b$. Such a subspace generates $\delta$: the subspaces contained in $H^0(E,\delta(-p))$ have codimension $k$ in the Grassmannian for each $p\in E$, and their union as $p$ varies has codimension at least $k-1$. The tensor product of two semistable bundles on a smooth curve in characteristic zero is semistable (see, for example, \cite{Andre}). This gives the last assertion.
\end{proof}

\begin{proposition}\label{prop:biell}
For $g\geq3$, $r\geq2$ and $2\leq k\leq g-1$, there exists a smooth ramified spin curve $(C,D_R,L)$, with $h^1(L)=0$, and a $k$-dimensional subspace of canonical differentials for which the multiplication map has maximal rank.
\end{proposition}
\begin{proof}
Take an elliptic curve $E$ and a line bundle $\delta$ of degree $g-1$. A general section of $\delta^2$ has simple zeros and defines a smooth branched double cover $f:C\to E$ of genus $g$. In particular $K_C\simeq f^*\delta$. Choose $N$ of degree $r$ and use Lemma~\ref{lem:spinpush} to obtain $L$ with $L^2=f^*(\delta\otimes N)$ and $F=f_*L$ semistable of degree $r$. Choose $U\subset H^0(E,\delta)$ by Lemma~\ref{lem:ellkernel}, and regard its pullback as a subspace of $H^0(C,K_C)$.

Projection formula identifies multiplication on $C$ with the map
\[
 U\otimes H^0(E,F)\longrightarrow H^0(E,\delta\otimes F).
\]
Its kernel and cokernel are respectively $H^0(E,M_U\otimes F)$ and $H^1(E,M_U\otimes F)$, since $H^1(E,F)=0$. The bundle $M_U\otimes F$ is semistable and
\begin{equation}\label{eq:ellchi}
 \chi(E,M_U\otimes F)=(k-1)r-2(g-1).
\end{equation}
If this integer is positive, $H^1(E,M_U\otimes F)=0$; if it is negative, $H^0(E,M_U\otimes F)=0$. Both statements follow from semistability and the trivial canonical bundle of $E$.

If the integer is zero, twist $L$ by $f^*P$ for a general $P\in\operatorname{Pic}^0(E)$. The direct image is then $F\otimes P$, and $N$ is replaced by $N\otimes P^2$. On an elliptic curve a semistable degree-zero bundle $G$ satisfies $H^0(E,G\otimes P)=H^1(E,G\otimes P)=0$ for general $P$: take a Jordan--H\"older filtration of $G$; a stable factor of degree zero admitting a section contains the saturation of the image of $\Ocal_E$, of degree at least zero. Stability forces rank one and the section then trivialises the factor. There are at most finitely many such twists for the given filtration. Apply this to $G=M_U\otimes F$. Thus the zero Euler characteristic case also gives maximal rank.

Finally the line bundle $N$ (or its replacement $N\otimes P^2$) has degree $r\geq2$, so it is base-point-free. Choose a reduced divisor in its linear system disjoint from the branch locus. Its inverse image $D_R$ consists of $2r$ distinct points and
\[
 L^2\simeq K_C(D_R).
\]
The twist, if needed, preserves semistability of $F$ and hence the vanishing of $H^1(L)$. Since $h^0(E,F)=r$ and $h^0(E,\delta\otimes F)=2g-2+r$, the rank is $\min\{kr,2g-2+r\}$, as required.
\end{proof}

\begin{proof}[Proof of Theorem~\ref{thm:multgeneral}]
For $k=1$, multiplication by any nonzero canonical differential is injective; this also proves the assertion for $g=1$. If $r=1$, then on the good locus $H^0(L)$ is generated by a single nonzero section, and multiplication by this section is injective on every canonical subspace. We may therefore assume $g,r\geq2$ and $k\geq2$. For $k=g$, use the hyperelliptic curve in Proposition~\ref{prop:hyper}, with the complete canonical system instead of the five-dimensional subsystem. The two summands of the multiplication map are surjective by the same monomial argument (Lemma~\ref{lem:p1} with $k=g$), since both $p$ and $q'$ are positive. For $2\leq k\leq g-1$ use Proposition~\ref{prop:biell}.

The reduced moduli stack of curves with a twisted spin structure and $r>0$ is connected and smooth, hence irreducible. Indeed, over a fixed smooth curve the roots are the pullback of the square map of the Picard variety by the map $D_R\mapsto K_C(D_R)$. Moving one Ramond point along loops avoiding the other markings gives the full integral homology lattice under the Abel--Jacobi map. The monodromy of the pulled-back square map is therefore the full group of translations by two-torsion. The root cover of the ordered configuration space is connected. Together with connectedness of the moduli of smooth marked curves, this proves the assertion; the scalar automorphisms of a root do not affect it. The good locus is nonempty by \cite[Section 4.7]{D} and open by semicontinuity. Over it the Grassmannian bundle of canonical $k$-planes is irreducible. The maximal-rank locus is a nonempty open subset of this Grassmannian bundle for each $k$, by the examples above and the determinantal description of rank. Its projection to the good spin moduli is open, since the Grassmannian projection is smooth, and dense by irreducibility. For every spin curve in this image, maximal rank holds on a nonempty open subset of the Grassmannian of canonical $k$-planes. Intersecting these open subsets of the spin moduli for $1\leq k\leq g$ proves the theorem.
\end{proof}

\begin{proof}[Proof of Theorem~\ref{thm:support} for equal Ramond counts]
The filtration estimate was proved in Section~\ref{sec:charge}. The upper bound follows from Corollary~\ref{cor:support} and $0\leq q\leq10r$. For $g=0$ it is attained by the balanced class; for $g=1$ or $r=1$ the assertion follows from Theorem~\ref{thm:exact}. Suppose $g,r\geq2$. Then $gr\geq2g-2+r$, and Theorem~\ref{thm:multgeneral} with $k=\min\{g,5\}$ gives
\[
 R_5(C,L)=\min\{5r,2g-2+r\}=D
\]
for a general curve with a twisted spin structure in the good locus. At the same-spin conjugate pair Theorem~\ref{thm:rank} gives nonvanishing of every initial class of distance at most $D$.

It remains to prove connectedness of the reduced homology-matching cover. For $g>0$, the monodromy of the marked-curve moduli on integral first cohomology is the full symplectic group: the mapping class group fixing the markings surjects onto the unmarked mapping class group, whose action on homology is generated by symplectic transvections. A loop realising a prescribed symplectic transformation may change the spin root. The point-moving loops of the preceding proof act trivially on ordinary homology and realise every translation by two-torsion on the roots. Composing with such a loop restores the chosen root without altering the symplectic transformation. Hence the monodromy on the reduced ramified spin moduli still surjects onto the symplectic group. It acts transitively on the fibre of the homology-matching cover (a torsor under the integral symplectic group). For $g=0$ the homology matching is unique. Since the reduced ramified spin moduli is connected, the product with its conjugate is connected as well. Transitivity of the monodromy on the fibres of the cover therefore shows that $\Hcal_{\red}$ is smooth and connected.

By regularity and the filtration estimate, the initial classes are holomorphic sections of $G_{d,d}\otimes\B_q|_{\red}$ on $\Hcal_{\red}$. Since this reduced space is connected and smooth, the zero locus of any such section nonzero at one point is a proper analytic subset. Intersecting the complements of these finitely many zero loci gives a dense open subset on which all the asserted initial classes are nonzero.
\end{proof}

\begin{remark}
On the hyperelliptic spin curves of Proposition~\ref{prop:hyper}, the rank can drop below the general value. For example, if $(g,r)=(7,3)$, formula \eqref{eq:hyperrank} gives $R_5(C,L)=13$ instead of $15$. Theorem~\ref{thm:rank} then gives vanishing of the initial classes at distances $14$ and $15$ from the balanced charge on the same-spin conjugate diagonal. More generally, on the reduced good spin moduli the condition $R_5(C,L)\leq\ell$ is closed: over the Grassmannian of $k=\min(g,5)$ canonical planes it means that the rank of the universal multiplication is at most $\ell$ for every plane, and the projection of its open complement is open. By Theorem~\ref{thm:rank}, this closed locus is exactly where the initial charge classes at displacement $\ell+1$ vanish on the same-spin conjugate diagonal (when $\ell+1\leq5r$).
\end{remark}

\section{Unequal Ramond counts}
We now allow $2r_L,2r_R$ Ramond punctures, both positive, on the two sides of the matching cover, with independent assignments of the common labels as in \cite[Section 13]{D}. Set $s_a=5r_a$, $r_*=\min(r_L,r_R)$, and index the sectors by the common charge displacement $\delta=q_L-s_L=q_R-s_R$. We use the coefficient bundles $\B_\delta^{\mathrm{rel}}$ and sections $\mu_\delta^{\mathrm{rel}}$ introduced in the Introduction.

\begin{theorem}\label{thm:unequal}
Suppose $r_L,r_R>0$. Then $\mu_\delta^{\mathrm{rel}}$ belongs to $\J_L^{|\delta|}\J_R^{|\delta|}\B_\delta^{\mathrm{rel}}$. It is identically zero if $|\delta|>D(g,r_*)$, and otherwise has nonzero initial class of bidegree $(|\delta|,|\delta|)$ on a dense reduced open subset of the matching cover. On the joint good locus its coefficient ideal is
\[
 \mathcal I(\mu_\delta^{\mathrm{rel}})=\mathfrak D_{|\delta|}(T\otimes\id_W),
 \qquad T=\gamma B_L^t\Delta^{-1}B_R\in\operatorname{Mat}_{r_L\times r_R}.
\]
\end{theorem}
\begin{proof}
The period normal form \eqref{eq:graph} applies with the respective ranks $r_a$. The top exterior tensor has total degree $s_L+s_R$ and the component tested by the quotient profiles has bidegree $(s_L-\delta,s_R+\delta)$, by the determinant comparison in \cite[Proposition 13.1]{D}. In the proof of Proposition~\ref{prop:ideal}, the two groups of factors now have sizes $s_L,s_R$. Their replacement counts $u,v$ still satisfy $u-v=\delta$, and the pure replacements $u=|\delta|,v=0$ or $u=0,v=|\delta|$ give precisely the minors of the rectangular mixed matrix or its transpose. The same Laplace expansion proves the ideal identity. The proof of Proposition~\ref{prop:initial} identifies its initial classes with the minors of $T_{1,1}\otimes\id_W$. Counting odd factors on each side and forgetting NS markings separately gives the upper bounds $|\delta|\leq5r_*$, $|\delta|\leq gr_*$ and, for $g\geq1$, $|\delta|\leq2g-2+r_*$. For $g=0$ the mixed matrix is zero. In using the forgetful maps here the remaining chiral label sets need not coincide: the paired cone \cite[(4.19)--(4.20)]{D} only requires the ordinary homology matching, and the quotient profiles and the Mumford line identifications are chiral. It is thus defined on the corresponding product with independent remaining labels, and the source-free section is pulled back with its NS line factors. These bounds and the filtration extend by the regularity in \cite[Proposition 13.1]{D} and density of the joint good locus. The balanced class is nonzero on that locus by the reduced top wedge.

It remains to prove sharpness when $g\geq1$. We may suppose $r_L\leq r_R$. Choose a good spin curve $(C,D_R,L)$ with $2r_L$ Ramond points and $R_5(C,L)=D(g,r_L)$, using Theorem~\ref{thm:multgeneral} when $g,r_L\geq2$ and the elementary cases of Theorem~\ref{thm:exact} otherwise. Choose an effective divisor $E$ of degree $r_R-r_L$ disjoint from $D_R$. The line bundle $L'=L(E)$ has $H^1(L')=0$ and satisfies $(L')^2=K_C(D_R+2E)$. Multiplication by the canonical section of $\Ocal_C(E)$ induces injections
\[
 H^0(L)\hookrightarrow H^0(L'),\qquad H^0(K_C L)\hookrightarrow H^0(K_C L'),
\]
which commute with multiplication by canonical differentials.

Fix the reduced curves $C$ and $\overline C$ and their natural homology matching. At the divisor $D_R+2E$ consider the multiplication arrays of \eqref{eq:DP} on $(C,L)$ and $(\overline C,\overline{L'})$ as tensors of spaces of sections. In conjugate canonical frames, the middle matrix $\Delta_0^{-1}$ is a nonzero scalar times a real positive definite symmetric matrix, as in the proof of Theorem~\ref{thm:rank}. Extend the image of a basis of $H^0(\overline L)$ to a basis of $H^0(\overline{L'})$. After the same positive square-root change of canonical rows on the two sides, the subarray of right columns from $H^0(\overline L)$ is the conjugate left array followed by the injection $H^0(K_{\overline C}\overline L)\hookrightarrow H^0(K_{\overline C}\overline{L'})$. Tensoring the arrays with the target identity preserves this property. By Lemma~\ref{lem:gram} and the choice of $L$, the resulting rectangular mixed matrix has a nonzero minor of each order $d\leq D(g,r_L)$ in the exterior algebra of the two odd conormal spaces.

To pass to reduced Ramond divisors, deform $D_R+2E$ to divisors of $2r_R$ distinct points on the fixed curve, lifting this deformation to square roots of $K_C(D_R+2E)$ through $L'$. Such a lift exists locally since multiplication by two on the Picard variety is \'etale. The vanishing of $H^1(L')$ persists by semicontinuity for the deforming right root. The spaces of sections of the spin bundle and its canonical twist are locally free and commute with base change, by Riemann--Roch and the vanishing of $H^1$. In local frames the multiplication arrays therefore vary holomorphically, with the same ordinary reduced periods. The nonzero minor persists for nearby reduced divisors. For these reduced divisors, \eqref{eq:DP} identifies the multiplication arrays with the initial mixed-period matrices, up to invertible frame changes and nonzero normalisation factors.

For each charge sign the nonzero minor gives a nonzero initial class by the rectangular replacement calculation. Pullback under the forgetful maps gives the assertion with NS markings. For positive Ramond counts the reduced matching cover is connected by the monodromy argument in the proof of Theorem~\ref{thm:support}, applied to each chiral moduli space with its own number of markings. The holomorphic identity theorem proves generic nonvanishing of all the specified classes on this cover.
\end{proof}

\section{The balanced Ward obstruction}
The Ward identities relate the coefficient ideals of adjacent charge sectors. To obtain these relations throughout $\Hcal$, we use the complementary duality on the exterior bundles of $X_L$ and $X_R$ given by \cite[(8.17), (8.28)--(8.31)]{D}.

\begin{lemma}\label{lem:fock}
Let $E$ be a non-degenerate quadratic space of dimension $2r$ and $W$ a five-dimensional space. On $\bigwedge^\bullet(E\otimes W)$ let $C_{ab}$ and $A_{ab}$, $1\leq a<b\leq5$, be the double creation and contraction operators associated with the quadratic form of $E$ and the dual bases of $W$ and $W^\vee$. The family $(C_{ab})$ is jointly injective in degree less than $5r$, and $(A_{ab})$ is jointly injective in degree greater than $5r$. In degree $5r$ their common kernels agree.
\end{lemma}
\begin{proof}
Choose a complex orthonormal basis $e_i$ of $E$, $1\leq i\leq 2r$, and a basis $v_a$ of $W$. Endow the exterior algebra with the Hermitian product for which the wedges of the $e_i\otimes v_a$ are orthonormal. Write $\varepsilon_{ia}$ for exterior multiplication and $\iota_{ia}$ for contraction by the dual basis element. Then
\[
 C_{ab}=\sum_i\varepsilon_{ia}\varepsilon_{ib},\qquad
 A_{ab}=\sum_i\iota_{ib}\iota_{ia}=C_{ab}^*.
\]
Operators with distinct $i$ commute in these even products. For fixed $i$ the commutator of the corresponding contraction and creation operators is $1-\varepsilon_{ia}\iota_{ia}-\varepsilon_{ib}\iota_{ib}$, by the Clifford relations. Thus, with $N$ the exterior degree operator,
\[
 \sum_{a<b}[A_{ab},C_{ab}]=4(5r-N).
\]
On an element $v$ of degree $p$ this gives
\[
 \sum_{a<b}\bigl(\|C_{ab}v\|^2-\|A_{ab}v\|^2\bigr)=4(5r-p)\|v\|^2.
\]
For $p<5r$ the joint kernel of the creation operators is zero, and for $p>5r$ the joint kernel of the contraction operators is zero. At $p=5r$ the displayed identity shows equality of the kernels.
\end{proof}

If two linear maps of finite-dimensional complex vector spaces have the same kernel, each factors through the other by a complex linear map (extend the induced map on the image to the whole target). Hence their values on a vector with coefficients in any complex superalgebra generate the same coefficient ideal. In particular, a jointly injective family of maps preserves the coefficient ideal, upon taking the sum of the ideals of its images. We apply this observation in local orthonormal residue frames, so that the matrices in Lemma~\ref{lem:fock} are constant. Tensoring with the exterior space on the other side does not change these assertions.

\begin{proof}[Proof of Theorem~\ref{thm:wardgeneral}]
Trivialise the common scalar line locally and use inverse complementary duality, including the fixed half-determinant factors, to write the normalised measure as $\sum_q F_q$, with $F_q$ of exterior bidegree $(2s-q,q)$. These are defined throughout $\Hcal$. The reconstruction theorem, proved in Section~\ref{sec:derived}, identifies them with the components of the projected period tensor, and with \eqref{eq:F} on the good locus. Its proof establishes the full Ward identities using the graded complementary duality and the intertwiner of \cite[(8.29)]{D}. The proof below only uses those identities; the reconstruction theorem does not depend on the present argument. Coefficient ideals are unchanged by these isomorphisms and by the nonzero charge phases.

Write $C_L,C_R,A_L,A_R$ for the respective families of double creation and contraction operators, using the same target pairs of indices on each side. In the Fock action the two chiral terms have opposite signs for the difference form. The identities in the bidegrees adjacent to $(s,s)$ therefore give
\begin{equation}\label{eq:wardadjacent}
 C_L F_{s+2}=C_R F_s,\quad A_R F_{s+2}=A_L F_s,\qquad
 C_R F_{s-2}=C_L F_s,\quad A_L F_{s-2}=A_R F_s,
\end{equation}
for each target pair, with the contraction convention of \cite[(8.28)]{D}. By Lemma~\ref{lem:fock}, $C_L$ and $A_R$ on $F_{s+2}$, and $C_R$ and $A_L$ on $F_{s-2}$, are jointly injective. Consequently
\[
 \begin{split}
 \mathcal I(F_{s+2})&=\mathcal I(C_R F_s)=\mathcal I(A_L F_s),\\
 \mathcal I(F_{s-2})&=\mathcal I(C_L F_s)=\mathcal I(A_R F_s).
 \end{split}
\]
At the middle degree Lemma~\ref{lem:fock} identifies the coefficient ideals of $C_L F_s$ and $A_L F_s$, and likewise on the right. The two sector ideals are thus equal. The degree-preserving $\mathfrak{gl}(W)$ action annihilates $F_s$ because it preserves every charge of the invariant sum. The off-diagonal actions on $F_s$ take values in distinct chiral bidegrees; hence their joint coefficient ideal is the sum of the four ideals in the last display. This is $\mathcal W_s$, proving the global equality. The argument is valid after any base change. On $\Hcal^\good$, Proposition~\ref{prop:ideal} at $d=2$ identifies this ideal with $\mathfrak D_1(T)^2$.

For $g=0$, $T=0$; for $g=r=1$, the scalar $t$ is a product of two odd functions and an even unit, so $t^2=0$. In these cases the adjacent sectors vanish globally by the charge-support bounds. For $r=0$ the Ward identity is tautological. If $g\geq2$ and $r>0$, Proposition~\ref{prop:sharp} at $d=2$ gives a nonzero initial class at every good reduced pair. If $g=1$ and $r\geq2$, the same follows from \eqref{eq:genusone}. Since the Ward operators have degree zero in the odd parameters, the global coefficient ideal equality and the filtration imply nonvanishing of the obstruction in bidegree $(2,2)$ at every such pair. This proves the theorem.
\end{proof}

The argument also gives global relations among the other charge ideals. In bidegree $(s+1,s+1)$ the creation identity is $C_L F_{s+1}=C_R F_{s-1}$; both families are jointly injective on the indicated components by Lemma~\ref{lem:fock}. Thus $\mathcal I(\mu_{s+1})=\mathcal I(\mu_{s-1})$. More generally, the creation identities $C_L F_{s+d+2}=C_R F_{s+d}$ and $C_R F_{s-d-2}=C_L F_{s-d}$ give
\[
 \mathcal I(\mu_{s\pm(d+2)})\subset\mathcal I(\mu_{s\pm d}),\qquad 0\leq d\leq s-2,
\]
by joint injectivity on the components farther from the middle degree. These inclusions hold throughout the matching cover.

\begin{corollary}\label{cor:unequalward}
For unequal positive Ramond counts the ideal of the Ward obstruction of the sector $\mu_0^{\mathrm{rel}}$ is globally equal to both coefficient ideals $\mathcal I(\mu_2^{\mathrm{rel}})$ and $\mathcal I(\mu_{-2}^{\mathrm{rel}})$. On the joint good locus the common ideal is $\mathfrak D_1(T)^2$ for the rectangular matrix of Theorem~\ref{thm:unequal}. The balanced sector is invariant precisely when $g=0$ or when $g=1$ and $r_*=1$. Otherwise the obstruction has a nonzero initial class of bidegree $(2,2)$ at every joint good reduced pair.
\end{corollary}
\begin{proof}
Apply Lemma~\ref{lem:fock} on each side at its own middle degree $s_a$, using the graded exterior duality and the Ward identities of Theorem~\ref{thm:reconstruct}. In \eqref{eq:wardadjacent} replace $F_{s+\delta}$ by the exterior component of bidegree $(s_L-\delta,s_R+\delta)$. The same injectivity and kernel argument proves the global equalities. The determinant ideal formula in Theorem~\ref{thm:unequal} gives $\mathfrak D_2(T\otimes\id_W)=\mathfrak D_1(T)^2$ by using two distinct target indices, as in Proposition~\ref{prop:ideal}. For $g\geq2$ the argument of Proposition~\ref{prop:sharp}, using one nonzero spin section on each side and two distinct target indices, applies without change to the rectangular mixed matrix. For $g=1$ and $r_*\geq2$ the calculation in \eqref{eq:genusone} applies to two rows and two columns of that matrix. Thus in both cases the obstruction already has a nonzero initial class of bidegree $(2,2)$ at every joint good reduced pair. In the other cases the charge support of Theorem~\ref{thm:unequal} gives global vanishing of the adjacent sectors.
\end{proof}

\begin{corollary}\label{prop:ward}
For two Ramond punctures, the balanced projection satisfies the Ward identities after base change to the good locus if and only if $t^2=0$. For every $g\geq2$, any number of NS markings, and any good reduced pair, there is a four-odd-parameter slice on which $t^2\ne0$.
\end{corollary}
\begin{proof}
The first assertion follows from the coefficient ideal identity in Theorem~\ref{thm:wardgeneral} with $T=(t)$. For the second, the infinitesimal odd-period map is surjective on each side by \eqref{eq:cup}, since $h^0(L)=1$. Choose a nonzero order-two minor $M$ of $\gamma\Delta_0^{-1}$. Lift the two coordinate vectors corresponding to its row indices to the left odd tangent space, and the two corresponding to its column indices to the right odd tangent space. In smooth local supercharts restrict to these four directions, with coordinates $\zeta_1,\zeta_2,\eta_1,\eta_2$, fixing the even coordinates at the reduced point. Formula \eqref{eq:powers} gives
\[
 t^2=-2\det M\,\zeta_1\zeta_2\eta_1\eta_2\ne0.
\]
Positive odd-degree corrections to $\Delta^{-1}$ contribute only degrees higher than four, which vanish on this slice. For NS markings lift the directions under the smooth forgetful map. The genus-two example of \cite[Section 10]{D} is the case $g=2$.
\end{proof}

\section{Derived periods and reconstruction of the measure}\label{sec:derived}
The derived period map gives a perfect complex whose cohomology records the jumps of $H^1(C,L)$. In the notation of \cite[Section 4.2]{D}, for a chiral family $\pi:X\to S$ put $D_C=R\pi_*Z^1_{X/S}$ and let $T_C$ be the cone of the constants in the relative topological complex. The latter has cohomology $H$ in degree one and $\Ocal_S$ in degree two, with the orientation trivialisation on the top cohomology. Denote by $\partial_C:D_C\to T_C[1]$ the derived ordinary period map and by $q_C:D_C\to\Pi E$ the derived residue map. Using top truncation, define
\[
 P_C=\operatorname{Fib}\bigl(D_C\xrightarrow{\partial_C}T_C[1]
 \longrightarrow\Ocal_S[-1]\bigr),
\]
where $\operatorname{Fib}(u)=\operatorname{Cone}(u)[-1]$ denotes the homotopy fibre. There is a natural morphism $P_C\to H\oplus\Pi E$: its first component is induced by the truncation triangle $H\to T_C[1]\to\Ocal_S[-1]$, and its second by restriction of $q_C$.

\begin{proposition}\label{prop:derivedperiod}
The complex $P_C$ is perfect of Tor-amplitude contained in $[0,1]$ and commutes with base change. On a split fibre its only cohomology groups are
\[
 H^0(P_C)=H^0(C,K_C)\oplus\Pi H^0(C,L),\qquad
 H^1(P_C)=\Pi H^1(C,L).
\]
For every quotient profile $\mathbf j$ there is a natural equivalence
\[
 B_{\mathbf j}\simeq\operatorname{Fib}\bigl(P_C\otimes V
 \longrightarrow (H\otimes V)\oplus\Pi\widehat Q_{\mathbf j}\bigr),
\]
where $\widehat Q_{\mathbf j}=\bigoplus_i\ell_i\otimes Q_i$ and the second component is the projected residue map.
\end{proposition}
\begin{proof}
The relative Poincar\'e sequence expresses $D_C$ in a triangle with $R\pi_*\Ocal_X$ and the relative topological complex, both perfect and compatible with derived base change. The truncation of the topological complex is also compatible with base change, since its cohomology is locally free. The map to $H$ on the fibre of the top connecting map is the map of fibres induced by $D_C\to T_C[1]$ over $\Ocal_S[-1]$. On a split fibre, the long exact sequence of the Poincar\'e triangle gives the even cohomology of $D_C$ as $H^0(C,K_C)$ in degree zero and $H^2(C,\mathbb C)$ in degree one, and its odd cohomology as $\Pi H^i(C,L)$ in degrees $i=0,1$. The top connecting morphism is the isomorphism of the even group in degree one with $H^2(C,\mathbb C)$, so taking the indicated fibre removes precisely that group. Local cancellation of invertible blocks, as in \cite[Lemma 5.4]{D}, gives the claimed amplitude of $P_C$. The last equivalence follows from \cite[Proposition 4.1]{D}: the homotopy fibre of $(\partial_C\otimes1_V,\Pi P_{\mathbf j}\circ(q_C\otimes1_V))$ can be taken first over the top truncation $\Ocal_S[-1]\otimes V$ and then over its fibre $(H\otimes V)\oplus\Pi\widehat Q_{\mathbf j}$. This is the iterated homotopy-fibre identity applied to the truncation triangle.
\end{proof}

On the good locus $P_C$ is the rank-$g|r$ period bundle, and Proposition~\ref{prop:derivedperiod} recovers \cite[Lemma 4.4, (4.27)]{D}; compare \cite[Lemma 6.1 and Proposition 6.2]{DO24}. The cohomological bad locus is the one studied in \cite{DO23}.

\subsection{A Lagrangian presentation of the derived periods}
Let $Y_C=H\oplus\Pi E$ with the form $\sigma\oplus(-\widetilde q_E)$, where $\sigma$ is the ordinary intersection form divided by $2\pi i$, in the convention of \cite[(4.14)--(4.17)]{D}. We first extend the Lagrangian sequence of \cite[(4.26)]{D} to the complex $P_C$. We extend the meromorphic jet construction of Felder, Kazhdan and Polishchuk \cite[Section 4.6, Proposition 4.13]{FKP19} by including Ramond residues.

Work locally on the base and choose an auxiliary divisor $p=(z=0)$ in a superconformal chart $(z,\theta)$ disjoint from the marked divisors. Choose $N$ sufficiently large that $R^1\pi_*\Ocal_X(Np)=0$ and $\pi_*\Ocal_X(-Np)=0$, with these vanishings also on the fibres. Set
\[
 \mathcal A_C=\pi_*\bigl(\Ocal_X(Np)/\pi^{-1}\Ocal_S\bigr),\qquad
 \mathcal U_C=\frac{z^{-N}\Ocal_S[[z]]\oplus z^{-N}\theta\Ocal_S[[z]]}
 {\Ocal_S+z^{N+1}\Ocal_S[[z]]+z^N\theta\Ocal_S[[z]]}.
\]
The second bundle consists of local primitives modulo constants and the indicated positive jets. Let $J_C\subset\mathcal U_C$ be its subbundle of holomorphic jets, of rank $N|N$. Differentiation identifies sections of $\mathcal A_C$ with closed relative forms having meromorphic primitives at $p$ of pole order at most $N$, and holomorphic elsewhere. In particular, the ordinary and Ramond periods extend to $\mathcal A_C$. Write $v_C:\mathcal A_C\to\mathcal U_C$ for the primitive jet and $u_C:\mathcal A_C\to\mathcal U_C/J_C$ for its principal part.

\begin{lemma}\label{lem:meromorphic}
The bundle $\mathcal U_C$ has a non-degenerate graded-skew form $b_C$, for which $J_C$ is Lagrangian. We use the raw normalisation on the chiral curve; on the right all forms and periods are transported as in \cite[Section 4.5]{D}. The map
\[
 (v_C,p_C,w_C):\mathcal A_C\longrightarrow\mathcal U_C\oplus Y_C
\]
is a Lagrangian inclusion for $b_C\oplus(-\sigma)\oplus\widetilde q_E$. Moreover $P_C$ is represented by $[\mathcal A_C\xrightarrow{u_C}\mathcal U_C/J_C]$ in degrees zero and one, compatibly with the map to $Y_C$.
\end{lemma}
\begin{proof}
For two local meromorphic primitives $f,g$, let $\lambda(df\wedge dg)$ be the canonical primitive in the contact line on the complement of the Ramond divisors, as in \cite[Section 3]{W}. In our convention the contact generator is $\varpi=dz+\theta\,d\theta$, with $d\varpi=(d\theta)^2$. Modulo $\varpi$, the differential of a contact one-form is multiplication by the Levi form. A closed two-form divisible by $\varpi$ is zero: writing it as a multiple of $\varpi\wedge d\theta$, its differential modulo $\varpi$ is the same multiple of $(d\theta)^3$. This proves existence and uniqueness of the contact primitive, by first matching the given two-form modulo $\varpi$ and then using closedness. Define $b_C(f,g)$ as the residue at $p$ of $f\,dg-\lambda(df\wedge dg)$, pulled back to a local even slice. This one-form is closed on the punctured disc, so its contour integral, and hence its residue, is independent of the slice. Adding a relative constant to a primitive does not change the residue, and interchanging $f,g$ gives graded skew-symmetry, since the sum with the appropriate Koszul sign is the differential of $fg$. In local superconformal coordinates write $f=a(z)+\theta\alpha(z)$ and $g=c(z)+\theta\gamma(z)$. For homogeneous $f$ of parity $|f|$, the coefficient of $(d\theta)^2$ in $df\wedge dg$, with coefficients on the left, is $(-1)^{|f|+1}\alpha\gamma$. Since the Levi form has coefficient $1$, the canonical primitive restricts on $\theta=0$ to $(-1)^{|f|+1}\alpha\gamma\,dz$. We obtain
\[
 b_C(f,g)=\operatorname{Res}_p\bigl((ac'+(-1)^{|f|}\alpha\gamma)\,dz\bigr).
\]
This is the residue pairing of \cite[Section 4.6]{FKP19}, expressed in our differential and coefficient conventions. In particular,
\[
 b_C(z^j,z^{-j})=-j\ (j\ne0),\qquad b_C(\theta z^j,\theta z^{-j-1})=-1.
\]
The odd sign is fixed, not a choice: for instance the superconformal change $z'=z+\theta\varepsilon z$, $\theta'=\theta+\varepsilon z$, with $\varepsilon$ odd, preserves the auxiliary divisor and gives $0=b_C(z',\theta'/(z')^2)=-\varepsilon-b_C(\theta z,\theta/z^2)\varepsilon$. The residue normalisation accounts for the factor $(2\pi i)^{-1}$ in \eqref{eq:periods}. The radical on primitives of pole order at most $N$ is exactly the denominator defining $\mathcal U_C$. Thus the quotient and its holomorphic jet subbundle are independent of the superconformal coordinate preserving the auxiliary divisor, by the intrinsic residue expression. The holomorphic jets form an isotropic subbundle of rank $N|N$.

For meromorphic closed forms $\xi,\xi'$ with local primitives $f,g$ at $p$, the bilinear relation is
\begin{equation}\label{eq:merobilinear}
 \sigma(p_C\xi,p_C\xi')-\widetilde q_E(w_C\xi,w_C\xi')=b_C(v_C\xi,v_C\xi').
\end{equation}
Work in a smooth trivialisation of the family over its reduced base. For intrinsically even arguments choose a smooth even slice as in \cite[Section 3]{W}, standard near the deleted discs, and apply Stokes coefficientwise in the odd base parameters to the pulled-back forms. Choose a smooth cut-off $\chi$ supported near $p$ and equal to one on a smaller disc, and put $F=\chi f$, $G=\chi g$. The smooth forms $\xi-dF$, $\xi'-dG$ extend across $p$ and have the original ordinary periods. On the complement of a small disc about $p$ their product is
\[
 \xi\wedge\xi'+d(-F\xi'+G\xi+F\,dG).
\]
Along the inner boundary the expression in parentheses is $g\,df$. With its clockwise orientation the integral is $2\pi i\operatorname{Res}_p(f\,dg)$, by integration of $d(fg)$. On the complement of the Ramond divisors we have $\xi\wedge\xi'=d\lambda(\xi\wedge\xi')$. Stokes' theorem, with the same orientation at each deleted disc, gives the additional term $-2\pi i\operatorname{Res}_p\lambda(df\wedge dg)$. At a Ramond divisor with local coordinates $(t,\vartheta)$ the contact form is $dt+t\vartheta\,d\vartheta$. For local primitives $f=a+\vartheta\alpha$ and $g=c+\vartheta\gamma$, the restriction of the contact primitive to the even slice has polar term $(-1)^{|f|+1}\alpha(0)\gamma(0)\,dt/t$. The clockwise boundary contribution divided by $2\pi i$ is thus $(-1)^{|f|}\alpha(0)\gamma(0)$. In the odd basis $\Pi e$ of the residue line the residues are $(\Pi e)\alpha(0)$ and $(\Pi e)\gamma(0)$. Their pairing by \eqref{eq:parityform} is exactly $(-1)^{|f|}\alpha(0)\gamma(0)$. Summing the boundary terms and dividing by $2\pi i$ proves \eqref{eq:merobilinear}, in the even-differential convention of \cite[Section 3]{W}. The identity extends to arbitrary homogeneous arguments by adjoining independent odd parameters and comparing their coefficients. In particular the calculation applies over a non-reduced superbase. On the right, transporting the ordinary intersection form to the common lattice changes the sign of the raw identity. Accordingly $b_R=-b_R^{\rm raw}$ and $w_R=iw_R^{\rm raw}$; the transported identity is again \eqref{eq:merobilinear}, with the same $\sigma$ as on the left.

As a check on the relative sign, take the split $\mathbb P^1$ with Ramond divisor $0+\infty$, auxiliary point $z=1$, and primitives $f=\theta$, $g=\theta/(z-1)$ in the global split odd generator of $L\simeq\Ocal_{\mathbb P^1}$ with square $dz/z$. The ordinary periods vanish, while the ordinary quadratic residue pairing is $\operatorname{Res}_0 dz/(z(z-1))+\operatorname{Res}_\infty dz/(z(z-1))=-1$. The graded pairing is therefore $+1$. In the NS coordinate $u=\log z$ at $1$, the local odd coefficient of $g$ is $1/(e^u-1)$, so $b_C(f,g)=-1$, in agreement with \eqref{eq:merobilinear}.

The Poincar\'e sequence with meromorphic primitives gives
\[
 0\to\pi_*\Ocal_X(Np)/\Ocal_S\to\mathcal A_C\xrightarrow{p_C}H\to0,
 \qquad R^1\pi_*(\Ocal_X(Np)/\pi^{-1}\Ocal_S)\simeq\Ocal_S.
\]
Here the last isomorphism is the top connecting map to the relative constant sheaf. Consequently $\mathcal A_C$ has rank $N+g|N+r$. The jet map is a split inclusion for $N$ large: on a split fibre a form with vanishing primitive jet is holomorphic and its ordinary differential or its spin section vanishes to order at least $N$ at $p$. Both spaces of such sections are zero for $N$ sufficiently large. The reduced maximal minors then give the inclusion over the full superbase. Equation \eqref{eq:merobilinear} and the ranks prove the Lagrangian assertion.

Finally, differentiation identifies the first term in the exact sequence of relative constant modules
\[
 0\to Z^1_{X/S}\to\Ocal_X(Np)/\pi^{-1}\Ocal_S\to\Ocal_X(Np)/\Ocal_X\to0.
\]
The last term has pushforward $\mathcal U_C/J_C$ in degree zero. The connecting maps of the Poincar\'e sequences for $\Ocal_X$ and $\Ocal_X(Np)$ commute with their inclusion, and the Ramond restriction maps commute because $p$ is disjoint from the Ramond divisors. After derived pushforward, the meromorphic middle term has top connecting map to $\Ocal_S[-1]$ inducing the isomorphism on $H^1$ displayed above. Its homotopy fibre is $\mathcal A_C[0]$. Taking homotopy fibres over this top cohomology in the triangle of the displayed sequence identifies $P_C$ with $[\mathcal A_C\to\mathcal U_C/J_C]$. The induced map to $H$ is the meromorphic ordinary period map, and the induced map to $\Pi E$ is meromorphic Ramond restriction. Thus the presentation represents the derived maps, not just their maps on fibre cohomology.
\end{proof}

\begin{corollary}\label{cor:derivedlag}
Locally on the chiral moduli space the derived period map fits into a distinguished triangle
\[
 P_C\longrightarrow Y_C\xrightarrow{\chi_C}P_C^\vee\longrightarrow P_C[1],
\]
where $\chi_C$ is its adjoint for the form of $Y_C$.
\end{corollary}
\begin{proof}
Write $v=v_C$, $y=(p_C,w_C)$ and $u=u_C$. Up to the sign on the principal-part summand, the cone of $P_C\to Y_C$ is represented in degrees $-1,0$ by
\[
 [\mathcal A_C\oplus J_C\longrightarrow\mathcal U_C\oplus Y_C],\qquad
 (a,j)\longmapsto(v(a)+j,y(a)).
\]
Indeed, quotienting by the contractible $J_C\to J_C$ summand gives $[\mathcal A_C\to(\mathcal U_C/J_C)\oplus Y_C]$ with map $(u,y)$, which is the cone after the sign change. Alternatively quotient by the inclusion of $\mathcal A_C$. Its Lagrangian property identifies the quotient with $\mathcal A_C^\vee$ using the negative of the ambient form. The resulting complex is $[J_C\to\mathcal A_C^\vee]$, with differential obtained by pairing $j$ with $v(a)$. Since $J_C$ is Lagrangian in $\mathcal U_C$, this pairing factors through $u(a)$ and identifies $J_C$ with $(\mathcal U_C/J_C)^\vee$. With the dual-complex sign this is $P_C^\vee$. The map from $Y_C$ is the adjoint of $y$; both quotient maps preserve the inclusion of $Y_C$. Write $B_C=\mathcal U_C/J_C$ and let $\ell:\mathcal U_C\oplus Y_C\to\mathcal A_C^\vee$ be the quotient by the Lagrangian, with the negative ambient pairing chosen as above, so $\ell(v(a),y(a))=0$ and $\ell(0,t)=\chi_C(t)$. The two quotient chain maps from the displayed complex are $(a,j)\mapsto a$, $(u_0,t)\mapsto(\overline u_0,t)$ and $(a,j)\mapsto j$, $(u_0,t)\mapsto\ell(u_0,t)$, respectively. Their kernels are the contractible identity complexes on $J_C$ and on $\mathcal A_C$. In the first quotient the differential is $(u,y)$; the nullhomotopy of $P_C\to Y_C\to\operatorname{Cone}(y)$ has components $a\mapsto a$ and $b\mapsto(-b,0)$ in degrees zero and one, using this cone sign. More explicitly, choose a splitting $s:B_C\to\mathcal U_C$ and write $v=su+j_v$, with $j_v$ valued in $J_C$. The induced comparison to $[J_C\to\mathcal A_C^\vee]$ is $a\mapsto-j_v(a)$ and $(b,t)\mapsto\ell(s(b),t)$, since $\ell(su(a),y(a))=-\ell(j_v(a),0)$. The nullhomotopy of $\chi_C y$ therefore has components $-j_v$ and $b\mapsto-\ell(s(b),0)$; the identity follows from $\ell(v(a),y(a))=0$. All these identities are identities of maps over the local superring.
\end{proof}

\subsection{Reconstruction of the spinor tensor}
We allow arbitrary Ramond counts $r_L,r_R\geq0$. Put $h=r_L+r_R$, $E=E_L\oplus E_R$ with the difference form, and define the matched period complex
\[
 \mathbb K=\operatorname{Fib}\bigl(P_L\oplus P_R\xrightarrow{p_L-p_R}H\bigr),
 \qquad w:\mathbb K\longrightarrow\Pi E.
\]
Here $w$ is induced by the phase-adjusted residue maps. By the construction below the even terms cancel locally. Write $[\Pi A\xrightarrow{\Pi d}\Pi B]$ for such a presentation, with $a=\rk A$, $b=\rk B$, $a-b=h$, and let $w:A\to E$ also denote the parity-reversed degree-zero residue map. The exterior map of $d\oplus w$ gives a section
\begin{equation}\label{eq:derivedplucker}
 \mathcal P=\operatorname{pr}_{b,h}\bigl(\bigwedge^a(d\oplus w)\bigr)
 \in\det B\otimes(\det A)^{-1}\otimes\bigwedge^h E,
\end{equation}
where the projection takes exterior degree $b$ in $B$. For $W$ as above, let $\mathcal P_W$ denote the same construction applied to $(d,w)\otimes1_W$.

\begin{proof}[Proof of Theorem~\ref{thm:reconstruct}]
Use the local models of Lemma~\ref{lem:meromorphic} on both sides and write $N_0=N_L+N_R$. The ordinary period map on the meromorphic forms is surjective, hence $\mathbb K$ is represented by
\[
 [\,\mathcal L\longrightarrow (\mathcal U_L/J_L)\oplus(\mathcal U_R/J_R)\,],
 \qquad \mathcal L=\ker(p_L-p_R:\mathcal A_L\oplus\mathcal A_R\to H).
\]
Its residue map is induced by $w_L\oplus w_R$. The primitive jet maps embed $\mathcal L$ as a subbundle of $(\mathcal U_L\oplus\mathcal U_R)\oplus\Pi E$, since they are split injections. With the transported right form and phase-adjusted residues of Lemma~\ref{lem:meromorphic}, equation \eqref{eq:merobilinear} gives $v_a^*b_a+w_a^*\widetilde q_a=p_a^*\sigma$. Matching ordinary periods therefore gives isotropy for the difference of the two forms $b_a\oplus\widetilde q_a$. The ordinary matching map is surjective of rank $2g|0$, so $\mathcal L$ has rank $N_0|N_0+h$, half the ambient rank. It is therefore Lagrangian. Put $J=J_L\oplus J_R$, and choose a local purely even subbundle $J_0\subset J$ lifting its reduced even part. The reduced even intersection of $\mathcal L$ with $J_0$ is zero: vanishing principal parts give two holomorphic differentials with matching ordinary periods, which must both vanish by \cite[Lemma 2.1]{D}. By Lagrangian duality the pairing map $\mathcal L\to J_0^\vee$ is surjective on the reduction, hence split surjective over the base. The intersection $\mathcal L\cap J_0^\perp$ has zero intersection with $J_0$ and maps as a split subbundle to the quotient, as is seen first on reduced fibres and then by invertible minors. Reduction by $J_0$ identifies $\mathcal L\cap J_0^\perp$ with a purely odd Lagrangian subbundle in $J_0^\perp/J_0$. The latter has no even rank and, after parity reversal and multiplication of the resulting symmetric form by $-1$, is an orthogonal bundle $U\oplus E$ with the original difference form on $E$, where $U$ is the auxiliary quadratic bundle of rank $2N_0$. The image $J'$ of $J/J_0$ in $U$ is maximal isotropic. The invertible even block cancels in the displayed complex, leaving $[\Pi A\to\Pi B]$ with $A$ maximal isotropic in $U\oplus E$, $B=U/J'$, and $(d,w)$ induced by projection.

On the relative Grassmannian of rank-$h$ quotients $\rho:E\twoheadrightarrow Q_0$, the fibre of $\mathbb K\to\Pi Q_0$ is represented after parity reversal by the square complex $[A\xrightarrow{(d,\rho w)}B\oplus Q_0]$. Its determinant section, with target order $B,Q_0$, is $(1\otimes\bigwedge^h\rho)\mathcal P$. Cancellation of an invertible block gives its Schur complement and the corresponding determinant-line trivialisation (\cite[Lemma 5.1 and Remark 5.3]{D}). A homotopy $w\mapsto w+Hd$ is a triangular row operation of determinant one. The fibre depends functorially on the derived residue map, which Lemma~\ref{lem:meromorphic} identifies for all auxiliary choices. Its determinant line is $\operatorname{Ber}(\mathbb K)\otimes\det Q_0$ by \cite[(5.1)]{D}. In a local frame the coordinate quotients recover all exterior coefficients; the functorial determinant identifications for these quotients therefore identify $\mathcal P$, including at its zeros.

We compare with the paired cone first in raw residue frames. For profiles $\mathbf j,\mathbf k$, put $P=\widehat Q_{\mathbf j}$, $Q=\widehat Q_{\mathbf k}^c$, and let $i_{\mathbf j}^{+}:P^\vee\hookrightarrow X_L$ be the ordinary dual quotient inclusion via $q_L$, as in \cite[Section 8.2]{D}. Retain the actual dual $(\Pi P)^\vee$ in the cone, with the evaluation identification of Section~2. If $p_1,\ldots,p_j$ is an ordinary frame of $P$, the inverse determinant of the odd dual frame is identified with $p_1\wedge\cdots\wedge p_j$, as prescribed in \cite[Remark 6.2]{D}. Thus no sign is inserted into the definition of the quotient line. The inclusion in the adjoint for $\sigma\oplus(-\widetilde q_L)$ satisfies
\[
 \widetilde q_L i_{\mathbf j}=P_{\mathbf j}^{\vee},\qquad
 i_{\mathbf j}=-i_{\mathbf j}^{+}
\]
in these frames: the matrix of $\widetilde q_L$ on the odd basis is $-q_L$. Although the inclusions have the same image, their induced determinant maps differ by $(-1)^j$. We tensor the period and jet maps with $W$. Proposition~\ref{prop:derivedperiod} gives the derived period fibres. The topological comparison is induced by the ordinary summand of their targets. The left complex $\Lambda_L=B_{\mathbf j,L}^\vee[-1]$ is the homotopy fibre of $(H^\vee\otimes W)\oplus\Pi P^\vee\to P_L^\vee\otimes W$, whereas $\Lambda_R^\vee=B_{\mathbf k,R}[1]$ is the cone of the right period map. Eliminating the invertible ordinary block $\sigma^{-1}\otimes1_W$ by $h=-\sigma p_Rz$ as in \cite[(8.13)]{D}, the remaining condition is the fibre of
\[
 (P_R\otimes W)\oplus\Pi P^\vee\longrightarrow (P_L^\vee\otimes W)\oplus\Pi Q,
 \qquad (z,\lambda)\longmapsto(\chi_L(p_Rz,i_{\mathbf j}\lambda),P_{\mathbf k}w_R^{\rm raw}z).
\]
Here the internal differentials are retained. Write $R=(P_R\otimes W)\oplus\Pi P^\vee=[R^0\xrightarrow{d_R}R^1]$, $f=(p_R,i_{\mathbf j}):R^0\to Y_L\otimes W$ and $g=P_{\mathbf k}w_R^{\rm raw}:R^0\to\Pi Q$, with the latter zero on the adjoined left source. In the following formulas the left jet bundles, $Y_L$ and their maps are tensored with $W$, which we suppress from the notation. Put $B_L^{\rm jet}=\mathcal U_L/J_L$. The common comparison complex is
\[
 [\mathcal A_L\oplus J_L\oplus R^0\longrightarrow
   \mathcal U_L\oplus Y_L\oplus R^1\oplus\Pi Q],
\]
with differential
\[
 (a,j,z)\longmapsto(v_L(a)+j,\,y_L(a)-f(z),\,d_Rz,\,g(z)).
\]
The following two chain maps exhibit the comparison; the left and right columns give their degree-zero and degree-one components:
\[
\begin{array}{ll}
 (a,j,z)\mapsto(a,z), & (u_0,t,z_1,q)\mapsto(\overline u_0,t,z_1,q),\\
 (a,j,z)\mapsto(-j,z), & (u_0,t,z_1,q)\mapsto(-\ell(u_0,t),z_1,q).
\end{array}
\]
The first quotient has differential $(u_L(a),y_L(a)-f(z),d_Rz,g(z))$, so is the homotopy pullback of $y_L$ and $f$ with the constraint $g$. The second is the fibre of $(\chi_Lf,g)$ in the model $[J_L\to\mathcal A_L^\vee]$ of $P_L^\vee$. Indeed $-\ell(v_L(a)+j,y_L(a)-f(z))=-\ell(j,0)+\chi_L f(z)$. The kernels are, respectively, the identity complex on $J_L$ and the identity complex on $\mathcal A_L$ (the latter embedded in the target by $(v_L,y_L)$). Both maps are degreewise split surjections, hence quasi-isomorphisms over the local superring. The identity differentials trivialise the kernel determinant lines, giving the quotient identifications before rephasing $Q$.

For a splitting $s:B_L^{\rm jet}\to\mathcal U_L$, write $v_L=su_L+j_v$. The lift $(a,z)\mapsto(a,-j_v(a),z)$ of the first quotient induces the comparison $(a,z)\mapsto(j_v(a),z)$ in degree zero and $(b,t,z_1,q)\mapsto(-\ell(s(b),t),z_1,q)$ in degree one. Its chain-map identity is precisely $\ell(su_L,y_L)=-\ell(j_v,0)$, the nullhomotopy in Corollary~\ref{cor:derivedlag}. In particular the ordinary and left residue targets carry $-\chi_L$ and the right quotient carries the identity, without any assumption on the existence of good points.

In the first quotient take the fibre over $H\otimes W$ first, then over the residue summands. Using the raw right residue gives
\begin{equation}\label{eq:globalextended}
 \mathcal C_{\mathbf j,\mathbf k}\simeq
 \operatorname{Fib}\bigl((\mathbb K\otimes W)\oplus\Pi P^\vee
 \xrightarrow{(w_L-i_{\mathbf j},\,P_{\mathbf k}w_R^{\rm raw})}\Pi X_L\oplus\Pi Q\bigr).
\end{equation}
Here $\mathbb K$ depends only on ordinary periods. Both residue frames in the comparison are raw; the right phase is introduced below. The two quotient chain maps commute with the inclusions and projections in the triangles obtained by adjoining the left source $\Pi P^\vee[0]$ and the right target $\Pi Q[-1]$; their maps on these terms are the identities. The graded determinant functor applied to these triangles, as in \cite[(8.20)--(8.23)]{D}, consequently identifies the comparisons with that at the zero profiles, tensored with the ordered quotient lines. Only the determinant line of the zero-profile complex is used here, not a determinant section of a rectangular differential.

In passing to the phase-adjusted model used in \eqref{eq:derivedplucker}, the square of residue constraints is
\[
\begin{array}{ccc}
 (\mathbb K\otimes W)\oplus\Pi P^\vee &\xrightarrow{(w_L-i_{\mathbf j},P_{\mathbf k}w_R^{\rm raw})}&\Pi X_L\oplus\Pi Q\\
 \Vert &&\downarrow\scriptstyle{1\oplus i\,\id_Q}\\
 (\mathbb K\otimes W)\oplus\Pi P^\vee &\xrightarrow{(w_L-i_{\mathbf j},P_{\mathbf k}w_R)}&\Pi X_L\oplus\Pi Q .
\end{array}
\]
Thus on the parity-reversed square determinant section the right quotient contributes $i^k$, where $k=\rk Q$. The raw quasi-isomorphisms do not contribute this factor. The common normalisation $i^{-5r_R}$ is imposed once, giving the weight $i^{k-5r_R}=i^\delta$.

In the purely odd presentation reverse parity and put $a'=5a$, $b'=5b$, $m=a'-b'$, $x=\rk X_L$, $j=\rk P$ and $k=\rk Q$. The square condition is $m+j=x+k$, and $x$ is even. Choose the left residue frame with $i_{\mathbf j}^{+}P^\vee$ first and write $X_L=i_{\mathbf j}^{+}P^\vee\oplus T$. With source ordered as $A\otimes W,P^\vee$ and target as $B\otimes W,i_{\mathbf j}^{+}P^\vee,T,Q$, the extended matrix has the form
\[
 \begin{pmatrix}d\otimes1_W&0\\ w_I&1_j\\ w_T&0\\ P_{\mathbf k}w_R&0\end{pmatrix}.
\]
The $+1_j$ block, rather than the $-1_j$ block in \cite[(8.24)]{D}, comes from $-i_{\mathbf j}=i_{\mathbf j}^{+}$. Expansion along its columns has sign $(-1)^{(a'+b')j}$. If $\alpha,\beta,\xi,p,q$ are the ordered determinant frames of $A\otimes W,B\otimes W,X_L,P,Q$, the target-first frame $\beta\xi qp\alpha^{-1}$ is interchanged into $\beta\alpha^{-1}\xi pq$ with sign $(-1)^{a'(x+j+k)+jk}$. The total sign is therefore
\[
 (-1)^{(a'+b')j+a'(x+j+k)+jk}=(-1)^{a'm+j}.
\]
Here $k=m+j-x$ and $x$ is even. Only $(-1)^{a'm}$ is common to all profiles. The factor $(-1)^j$ is the sign of graded complementary duality: for $v\in\bigwedge^{x-j}X_L$, $\lambda\in\bigwedge^j P^\vee$,
\begin{equation}\label{eq:gradedduality}
 \mathcal D_-(v)(\lambda)=\bigl(\bigwedge^j i_{\mathbf j}\bigr)(\lambda)\wedge v
 =(-1)^j\bigl(\bigwedge^j i_{\mathbf j}^{+}\bigr)(\lambda)\wedge v.
\end{equation}
Thus $\mathcal D_-$ is the complementary duality $\mathcal D_+$ with the negative quadratic identification on the left. Evaluation over the quotient Grassmannians and Borel--Weil give one scalar-line isomorphism $\Phi_-$ such that
\begin{equation}\label{eq:normalisedcomparison}
 (\Phi_-\otimes1)\mathcal D_-(\mathcal P_W)_\delta
 =i^\delta\mu_\delta^{\mathrm{rel}}.
\end{equation}
With $\mathcal D_+$, the positive identification of \cite[(8.17)]{D}, and $\Phi_+=(-1)^{5r_L}\Phi_-$, the right-hand side becomes $(-1)^\delta i^\delta\mu_\delta^{\mathrm{rel}}$. The comparisons agree at $\delta=0$, but the odd displacement sign cannot be absorbed into a common scalar. The weights $(-i)^\delta$ correspond to the opposite right phase in \cite[(4.18)]{D}; in \eqref{eq:normalisedcomparison} the phase remains $i$. Neither the raw cone nor the ordered quotient identifications of \cite[Sections 5--7]{D} have been changed. On the good locus $\mathbb K=\Pi K$, recovering the exterior comparison with the graded sign made explicit.

A direct test of the relative sign is available for $g=r=1$. Write $b_L,b_R$ for the two odd period entries and $t=\gamma b_Lb_R/\Delta$; thus $t^2=0$, but $t\ne0$ on the product of the two odd first-order bases by \eqref{eq:DP}. Work first in one target direction. Choose unit vectors $s_1,s_2$ in the two residue sign lines on each side, rescaling the odd form and choosing the sign of $s_2$ so that $e=s_1+i s_2$. Take $f=(s_1-i s_2)/2$. For left and right quotient maps $P,Q$ of the same rank $j$, write $P_e=P(e_L)$, $P_f=P(f_L)$, $Q_e=Q(e_R)$ and $Q_f=Q(f_R)$. In the right-coefficient dual frames of Section~2, the raw cone differential after ordinary topology is eliminated, as in \cite[(8.13)]{D}, has the following matrix, with the right even and odd forms followed by the left dual quotient in the source, and the left even and odd dual forms followed by the right quotient in the target:
\[
 \begin{pmatrix}
 \gamma\Delta&-\gamma b_R&-\gamma b_L P_f^t\\
 -\gamma b_L&0&-P_e^t\\
 -i\gamma Q_f b_R&-iQ_e&0
 \end{pmatrix}.
\]
Eliminating its invertible even block leaves the purely odd matrix
\[
 H_j=\begin{pmatrix}-t&-P_e^t\\-iQ_e&it Q_f P_f^t\end{pmatrix}.
\]
For $j=1$ take $P,Q$ to project to the first puncture, so that $P_e=Q_e=1$ and $P_f=Q_f=1/2$. For $j=2$ take both full quotients in the ordered hyperbolic frames $(e,f)$. Then
\[
 \det H_1=-i,\qquad
 H_2=\begin{pmatrix}-t&-1&0\\-i&0&0\\0&0&it\end{pmatrix},\qquad \det H_2=t.
\]
In the ordered coefficient line, the target-first frame interchanges the right and left quotient determinants, contributing $(-1)^j$; moving the inverse determinant of the right odd form past both quotient lines gives $(-1)^{2j}=1$. For the five target directions choose the first profile of rank one in every direction, and the second of rank two in one direction and rank one in the other four. These are puncturewise profiles of charges $5,6$: all five directions at the first puncture and, for charge $6$, one at the second. Changing the frames of the full quotients back to the puncture order changes both calculations by the same determinant factors. Grouping source and target by target direction uses the same permutations, so the two ordered raw coefficients are $i^5$ and $t i^4$, up to their common scalar. Their ratio is $-it$ in the specified frames; after the weight $i$ in charge $6$ it is $t$.

Independently, the one-direction Pl\"ucker tensor is $(e_L+t f_R)\wedge(e_R+t f_L)$. With volume $e_L\wedge f_L$ and the chosen quotients, positive complementary evaluation gives $-1$ for rank one and $t$ for rank two. Negative complementary evaluation therefore gives $1$ and $t$. Tensoring the five evaluations introduces no relative sign: regrouping left and right exterior degrees and then moving the left dual quotient factors gives the exponent $\sum_{a<b}((2-j_a)j_b+j_a(2-j_b))$, which is even. Hence the ratio under $\mathcal D_-$ is $t$, as in the raw cone with its prescribed weight, whereas $\mathcal D_+$ gives $-t$. This tests the sign in an actual odd displacement without appealing to Ward invariance or to the determinant comparison above.

In $U\oplus E$ the top wedge of $A\otimes W$ is spin invariant with the half-determinant character \cite[Lemma 8.4]{D}. Projection $\bigwedge^\bullet(U\otimes W)\to\det((U/J')\otimes W)$ in degree $5N_0$, twisted by $(\det W)^{-N_0}$, is an invariant functional with target the trivial representation $(\det(U/J'))^5$. Indeed, split $U$ into $J'$ and an isotropic complement. The functional selects the top wedge of the complement and kills all other monomials. Creation and contraction each use one vector in each half: creation introduces a $J'$ factor, while contraction cannot reach the selected top degree in the complement. The degree-preserving character is cancelled by $(\det W)^{-N_0}$. The remaining factor $(\det W)^{-h}$ is the residue half-determinant character. Thus the projection to $\mathcal P_W$ is equivariant over the even subring. Complementary duality intertwines the action with the puncture spinor action by \cite[(8.28)--(8.31)]{D}, with the determinant character for unequal counts as in its Section 13. Replacing the left quadratic identification by its negative composes the duality with the left exterior parity operator. This operator commutes with the action: the degree-preserving operators and the double creation and contraction operators preserve left exterior parity. Thus the graded-dual sign just computed does not affect equivariance. The full measure is therefore invariant under $\Spin(10)$, and each parity summand is invariant because puncture parity projections commute with the action.

Let $I_e$ be the coefficient ideal of $\mathcal P$ in bidegree $(r_L-e,r_R+e)$, taking it to be zero for bidegrees outside the exterior ranges. In a basis of $W$, the tensorised exterior product factors into five copies of \eqref{eq:derivedplucker}, since the auxiliary degree is top in each summand. The five target degrees give a direct decomposition, and after complementary duality every product with $e_1+\cdots+e_5=\delta$ occurs, up to sign and a common unit. Consequently
\begin{equation}\label{eq:globalcharge}
 \mathcal I(\mu_\delta^{\mathrm{rel}})=\sum_{e_1+\cdots+e_5=\delta}I_{e_1}\cdots I_{e_5}.
\end{equation}

\end{proof}

\begin{corollary}\label{cor:globalreflection}
For arbitrary Ramond counts and every relative charge $\delta$, the coefficient ideals satisfy on the entire homology-matching cover
\[
 \mathcal I(\mu_\delta^{\mathrm{rel}})=\mathcal I(\mu_{-\delta}^{\mathrm{rel}}).
\]
\end{corollary}
\begin{proof}
Use the orthogonal presentation of Theorem~\ref{thm:reconstruct} over the local even ring. Choose orthogonal volume frames of $U$ and $E$. The middle Hodge operator on $U\oplus E$ preserves the line $\det A$, because it sends the Pl\"ucker line of a maximal isotropic direct summand to that of its orthogonal complement, which is itself. This identity holds over the local ring: a hyperbolic frame adapted to $A$ reduces it to the exterior basis calculation. Likewise the covector extracting $\det(U/J')$ spans $\det\operatorname{Ann}(J')$, identified by the quadratic form with $\det J'$, and is a middle Hodge eigenline. On exterior bidegree $(b,h)$ the Hodge operator of the orthogonal sum is the product of the two middle Hodge operators up to a fixed sign. Contracting the Pl\"ucker tensor with the auxiliary covector in \eqref{eq:derivedplucker} gives $*_E\mathcal P=c\mathcal P$ for a unit $c$; this holds also at the zeros of $\mathcal P$. Since $E_L$ and $E_R$ are orthogonal, $*_E$ interchanges the bidegrees $(r_L-e,r_R+e)$ and $(r_L+e,r_R-e)$ by an isomorphism. Thus $I_e=I_{-e}$. Negating the five indices in \eqref{eq:globalcharge} proves the equality, independently of the local volume frames.
\end{proof}

\section{Spin cohomology jumps and vanishing of the measure}
We first deduce the order of vanishing along the spin cohomology jump loci directly from the cohomology of the paired cone.

\begin{proof}[Proof of Theorem~\ref{thm:jump}]
For a pair of quotient profiles of relative charge $\delta$, let $F_a$ be the rank-five odd matter bundle on a reduced fibre, as in \cite[(3.6)]{D}. Its elementary modification satisfies
\[
 L_a(-D_{R,a})\otimes V\subset F_a\subset L_a\otimes V,
 \qquad \chi(F_a)=-\delta
\]
(with the conjugate target on the right). The first inclusion and Serre duality give $h^0(F_a)\geq5h^1(L_a)$; the second gives a surjection on $H^1$, so $h^1(F_a)\geq5h^1(L_a)$. Consequently
\[
 h^0(F_a)\geq5k_a+\max\{-\delta,0\},\qquad
 h^1(F_a)\geq5k_a+\max\{\delta,0\}.
\]
By \cite[(5.3)--(5.4) and Proposition 13.1]{D}, the paired cone has purely odd fibre cohomology in degrees zero and one, of equal dimension $h^1(F_L)+h^0(F_R)\geq M:=5(k_L+k_R)+|\delta|$. Locally on $S$, \cite[Lemma 5.4]{D} gives a presentation by an even square matrix $D$ between purely odd bundles of rank $m$. In a local splitting write $D=D_0+D_+$ with $D_+$ in $\J_S^2$ and $D_0$ the lift of the reduced matrix. At every reduced point $D_0$ has rank at most $m-M$. Its minors of order greater than $m-M$ therefore vanish identically on the reduced chart. In the column expansion of $\det(D_0+D_+)$ each nonzero term contains at least $M$ columns of $D_+$. Thus $\det D\in\J_S^{2M}$.

The estimate holds for every choice of the quotient parameters. In the Borel--Weil identification of \cite[Proposition 7.2]{D}, the coefficient tensor for a fixed pair of profiles is a section of the space of global sections of the corresponding determinant line on a product of quotient Grassmannians, tensored with the common scalar line. After trivialising the target and scalar lines, evaluations at finitely many fixed quotient points give an injective complex linear map on this finite-dimensional space: the intersection of all evaluation kernels is zero. Such a map admits a complex linear left inverse, which remains a left inverse over $\Ocal_S$. The coefficient tensor therefore belongs to the same power $\J_S^{2M}$. Summing over profiles gives the asserted estimate.
\end{proof}

On a purely odd family based at $x$, the sector vanishes if the odd dimension is less than $10(h^1(L_L)+h^1(L_R))+2|\delta|$.

To prove Theorem~\ref{thm:pfaffian}, we reduce the Lagrangian presentation to an alternating matrix and an identity block. Write $m=h^1(C_L,L_L)+h^1(C_R,L_R)$ at the reduced point under consideration. By Proposition~\ref{prop:derivedperiod} and the surjectivity of the reduced ordinary matching map, this is the dimension of the cokernel of $d$ in Theorem~\ref{thm:reconstruct}.

\begin{proposition}\label{prop:jumpnormal}
Locally at such a point the scalar tensor $\mathcal P$ of Theorem~\ref{thm:reconstruct}, up to its determinant-line identification, is represented by the minors using all of the first $m$ rows and any $h$ of the last $2h$ rows of
\begin{equation}\label{eq:jumpnormal}
 \begin{pmatrix}S&M\\0&I_h\\-M^t&N\end{pmatrix},
 \qquad S^t=-S,\quad N^t=-N,
\end{equation}
where $S$ is $m\times m$ and $M$ is $m\times h$. Let $K=\left(\begin{smallmatrix}S&M\\-M^t&N\end{smallmatrix}\right)$, $F=\{1,\ldots,m\}$ and $G=\{m+1,\ldots,m+h\}$. Define the local ideal $\mathfrak p$ by the Pfaffians $\operatorname{Pf}(K_{F\cup I,F\cup I})$ for $I\subset G$ with $m+|I|$ even, taking the empty Pfaffian to be $1$. Then
\[
 \mathcal I(\mathcal P)=\mathfrak p^2,\qquad
 \sum_\delta\mathcal I(\mu_\delta^{\mathrm{rel}})=\mathfrak p^{10}.
\]
The local ideals $\mathfrak p$ glue to a coherent ideal sheaf on the homology-matching cover, independently of the meromorphic presentations and reductions. They can be computed with $N=0$ in the bordered Pfaffians. The underlying reduced closed locus of $\mathfrak p$ is the locus where $h^1(L_L)+h^1(L_R)>0$. If $\mathfrak a$ is generated by the entries of $S,M$, then $\mathfrak p\subset\mathfrak a^{\lceil m/2\rceil}$. For $m=1$ one has $\mathfrak p=\mathfrak a$; for $m=2$ one has $\mathfrak p=(S_{12})+\mathfrak D_2(M)$.
\end{proposition}
\begin{proof}
Under the perfect pairing of $J'$ with $U/J'$, the annihilator of the image of $d:A\to U/J'$ is $A^\perp\cap J'=A\cap J'$. Choose a splitting $J'=J_1\oplus J_2$ lifting the decomposition on the reduced fibre with $J_1=A\cap J'$ there and $\rk J_1=m$. The projection of $d$ to $J_2^\vee$ is split surjective locally. Reducing the Lagrangian $A$ by $J_2$, namely taking $(A\cap J_2^\perp)$ in $J_2^\perp/J_2$, cancels this invertible block of $d$. Since $J_2$ pairs surjectively with $A$, one can choose a dual isotropic summand in $A$; the associated hyperbolic splitting shows that the reduced Lagrangian is a direct summand of $J_2^\perp/J_2$. The reduced auxiliary space is hyperbolic on $J_1\oplus J_1^\vee$, and the residue space $E$ is unchanged. At the given point the resulting Lagrangian contains $J_1$ and is therefore $J_1\oplus K_0$, with $K_0$ maximal isotropic in $E$. Lift a hyperbolic frame $E=K_0\oplus K_0^\vee$ locally, using the same notation for the lifted summands. Projection of the Lagrangian to $J_1\oplus K_0$ is invertible at the reduced point, hence over the local even ring. Its graph matrix is alternating by isotropy, with blocks $S,M,-M^t,N$. Projection to $J_1^\vee$ and $E$ gives \eqref{eq:jumpnormal}. The cancellation preserves the tensor of \eqref{eq:derivedplucker} under the determinant isomorphism.

Expansion along the selected identity rows in \eqref{eq:jumpnormal} identifies the indicated minors, up to sign, with $\det K_{F\cup I,F\cup J}$ for $I,J\subset G$ and $|I|=|J|$; conversely every such minor occurs. The required determinant--Pfaffian relation can be seen by a change of exterior basis (cf. \cite[Theorem 6.4 and its proof]{BHH}). Work first with a universal alternating matrix $K$ of size $m+h$. In the exterior algebra on two copies with bases $u_i,v_i$, set $g_i=u_i+v_i$, $h_i=u_i-v_i$. Then
\[
 \omega=\sum_{i,j}K_{ij}g_i\wedge h_j
 =2\sum_{i<j}K_{ij}(u_i\wedge u_j-v_i\wedge v_j).
\]
For each $d$, the coefficients of $\omega^d/d!$ in the $g,h$ basis are, up to the common sign $(-1)^{d(d-1)/2}$, the minors $\det K_{P,Q}$ with $|P|=|Q|=d$. In the $u,v$ basis the coefficient with index sets $P,Q$ is
$2^d(-1)^{|Q|/2}\operatorname{Pf}K_{P,P}\operatorname{Pf}K_{Q,Q}$ if $|P|,|Q|$ are even and $|P|+|Q|=2d$, and is zero otherwise. Since the change of exterior basis is invertible over $\mathbb C$, the two families span the same space of polynomials, including $d=0$.

Assign to $K_{ij}$ the multidegree $e_i+e_j$ in $\mathbb Z^{m+h}$, with $e_i$ the standard basis. A minor with row and column sets $P,Q$ has degree $\mathbf 1_P+\mathbf 1_Q$, and a product of two principal Pfaffians has the analogous degree. Project the equality of polynomial spans onto the sum of the degrees with $i$-th coordinate $2$ for every $i\in F$. This retains precisely the minors whose row and column sets contain $F$, and the products of Pfaffians whose two index sets contain $F$. Specialising this equality of spans to the local even ring gives $\mathcal I(\mathcal P)=\mathfrak p^2$. Summing \eqref{eq:globalcharge} over $\delta$ gives the second identity.

To remove $N$, let $x_i,y_j$ be exterior generators dual to the first $m$ and last $h$ graph coordinates, respectively. Put
\[
 \omega_S=\sum_{i<j}S_{ij}x_i\wedge x_j,\quad
 \omega_M=\sum_{i,j}M_{ij}x_i\wedge y_j,\quad
 \omega_N=\sum_{i<j}N_{ij}y_i\wedge y_j.
\]
The component of full $x$-degree in $\exp(\omega_S+\omega_M+\omega_N)$ has coefficients generating $\mathfrak p$. Multiplication by $\exp(\omega_N)$ is an invertible endomorphism of that exterior module, so the same ideal is obtained with $N=0$. If $\mathfrak s,\mathfrak t$ are the ideals of the entries of $S,M$, respectively, the remaining exponential gives the refinement
\begin{equation}\label{eq:pfbigrade}
 \mathfrak p\subseteq
 \sum_{\substack{0\leq k\leq\min(m,h)\\m-k\text{ even}}}
 \mathfrak s^{(m-k)/2}\mathfrak t^k.
\end{equation}
Indeed its component of $y$-degree $k$ comes from $\omega_S^{(m-k)/2}\omega_M^k/(((m-k)/2)!k!)$. This proves the asserted order bound, and for $m=1,2$ gives exactly the entries of $M$, respectively $S_{12}$ and the two-row minors of $M$.

To identify the support, use the presentation $[\Pi A\to\Pi B]$ of Theorem~\ref{thm:reconstruct}. At a reduced point $d$ is surjective if and only if the total spin jump is zero. If it is surjective, $w|_{\ker d}$ is injective, since its kernel is $A\cap J'$, the annihilator of $\operatorname{im}d$. A basis of $A$ extending a basis of $\ker d$ then gives a nonzero coefficient of $\mathcal P$. If $d$ is not surjective all the selected minors vanish. Laplace expansion also gives $\mathfrak p^2=\mathcal I(\mathcal P)\subseteq\mathfrak D_b(d)$, where $\mathfrak D_b(d)$ is the ideal of maximal target-rank minors. Their images in the reduced structure sheaf have the same radical; no equality of the two ideals on the superbase is asserted.

To prove descent of $\mathfrak p$, we describe its generators directly in a Clifford module. For a split quadratic bundle $V_0$ over the local even ring, a maximal isotropic direct summand $A_0\subset V_0$, and an isotropic direct summand $J_1\subset V_0$, take a local spinor module $\Sigma$ for the full Clifford algebra of $V_0$. Set
\[
 \ell_{A_0}=\{s\in\Sigma:c(a)s=0\text{ for all }a\in A_0\},\qquad
 Q_{J_1}=\Sigma/\sum_{j\in J_1}c(j)\Sigma,
\]
where $c$ denotes Clifford multiplication. In hyperbolic frames adapted to $A_0$ and to $J_1$, respectively, these are a line and a locally free quotient. The coefficient ideal of the map $\ell_{A_0}\to Q_{J_1}$ is invariant under isometries of the triple $(V_0,A_0,J_1)$. The full Clifford algebra is locally a matrix algebra, so changing the spinor module by a line twist preserves this ideal. For the presentation after cancellation in \eqref{eq:jumpnormal}, take $V_0=J_1\oplus J_1^\vee\oplus E$ and $A_0$ its graph over $J_1\oplus K_0$. In the exterior module $\bigwedge^\bullet(J_1\oplus K_0)^\vee$, the graph spinor is the exponential of the alternating two-form of $K$ (up to the sign convention for the graph). Its coefficients are the principal Pfaffians: the annihilation equations follow from $\iota_x\exp(\omega)=(\iota_x\omega)\wedge\exp(\omega)$, with the sign of $\omega$ chosen for the graph. The action of $J_1$ is by contraction. The sum of the images of these contractions is spanned by the exterior monomials omitting at least one index of $F$, so $Q_{J_1}$ retains exactly the full-$F$ coefficients. The resulting ideal is $\mathfrak p$.

Let $T_1\subset J_1$ be a direct summand such that $A_0\to T_1^\vee$ is surjective, and choose a dual summand $D_1\subset A_0$. In the hyperbolic splitting for $T_1\oplus D_1$ write $A_0=D_1\oplus A_1$ and $J_1=T_1\oplus J_2$; the summands $A_1,J_2$ lie in the orthogonal complement, representing the reduction by $T_1$. The spinor module is $\bigwedge^\bullet T_1^\vee$ tensored with the spinor module of the complement. Since $D_1$ acts by exterior multiplication and $T_1$ by contraction, the pure spinor line is $\det T_1^\vee\otimes\ell_{A_1}$ and the Clifford quotient is $\det T_1^\vee\otimes Q_{J_2}$. Their natural map is $1\otimes(\ell_{A_1}\to Q_{J_2})$, which has the same coefficient ideal. This also applies to further cancellations on overlaps.

To compare the even and odd cancellations, use the graded-skew triple $(\mathcal V,\mathcal L,J)$ before parity reversal, with $\mathcal V=(\mathcal U_L\oplus\mathcal U_R)\oplus\Pi E$. At a reduced point $x$, the combined cancelled summand $T\subset J$ has fibre complementary to $\mathcal L_x\cap J_x$ and rank $N_0|N_0-m$. Choose $D\subset\mathcal L$ paired perfectly with $T$, and put $J_1=J\cap D^\perp$. Then $J=T\oplus J_1$, with $(J_1)_x=\mathcal L_x\cap J_x$. Any other such summand $T'$ is the graph of a map $T\to J_1$, after shrinking the chart. The projection $T'\to T$ is invertible since both summands are complementary to $\mathcal L_x\cap J_x$ on the fibre. Write $T'=\{t+\varphi(t):t\in T\}$ with $\varphi:T\to J_1$. Since $J_1\perp D$, the map $t\mapsto t+\varphi(t)$ together with the identity on $D$ is an isometry of the hyperbolic summands. On $(T\oplus D)^\perp$ extend it by $v\mapsto v+d_v$, where $d_v\in D$ is the unique solution of $\langle d_v,t\rangle=-\langle v,\varphi(t)\rangle$ for all $t\in T$. Here the brackets denote the ambient graded form, with homogeneous arguments in the indicated order. The equation gives orthogonality to $T'$ because $D\perp J_1$. The extension preserves the form, since the original complement is orthogonal to $D$ and $D$ is isotropic; it is invertible by the same construction in reverse. It fixes $J_1$ because $J$ is isotropic. It preserves $\mathcal L=D\oplus(\mathcal L\cap(T\oplus D)^\perp)$ since $d_v\in D$. Thus it preserves $\mathcal L,J$ and induces an isometry of the reduced triples $(T^\perp/T,\operatorname{im}(\mathcal L\cap T^\perp),J/T)$ and the analogous triple for $T'$. They are purely odd, so the Clifford description identifies their ideals after parity reversal. Successive transverse reductions are reduction by the inverse image of the second summand in the first isotropic subbundle.

Increasing the auxiliary pole bound from $N$ to $N'>N$ adds an isotropic summand $T_{\rm aux}$ of holomorphic jets of orders $N+1,\ldots,N'$ in the even modes and $N,\ldots,N'-1$ in the odd modes. By the residue pairing, the annihilator of these added jets consists of jets of pole order at most $N$, and $T_{\rm aux}^\perp/T_{\rm aux}$ is the old jet space. Orthogonality to $T_{\rm aux}$ imposes the old pole bound, and the quotient retains exactly the old jets and residues of those meromorphic forms. On a reduced fibre an element of $\mathcal L_x\cap (T_{\rm aux})_x$ thus has the old pole bound and zero old jets; the injectivity in Lemma~\ref{lem:meromorphic} forces it to vanish. Lagrangian duality then makes the pairing with $T_{\rm aux}$ split surjective locally, so reduction is transverse and gives precisely the old matched Lagrangian over the superring. For an additional disjoint auxiliary point, take its full holomorphic jet summand instead. Lemma~\ref{lem:meromorphic} applies to a disjoint union: the jet spaces, principal parts and local residue pairings are direct sums, and the Poincar\'e sequence uses the sum of the auxiliary divisors. The older model still has vanishing $R^1$ and injective reduced jet map, so the same argument proves transversality. These reductions depend only on the pole filtration and its residue annihilator. Disjoint auxiliary points give a common refinement; coinciding points can each be compared with a third disjoint point. Complete both sequences of cancellations in the enlarged model to the indicated rank at $x$. The comparison of $T,T'$ and compatibility with further odd reductions identify the ideals in the local even ring, not just their squares. The splittings use invertible minors and the Clifford quotient is locally free, so the comparisons commute with base change. Extending to the structure sheaf gives a coherent ideal $\mathfrak p$ on $\Hcal$.
\end{proof}

\begin{corollary}\label{cor:uniformpf}
Under the hypotheses of Theorem~\ref{thm:jump}, put $k=k_L+k_R$. Then
\[
 f^*\mu_\delta^{\mathrm{rel}}\in
 \J_S^{\max\{10k+2|\delta|,\,20\lceil k/2\rceil\}} f^*\B_\delta^{\mathrm{rel}}.
\]
In particular the total coefficient ideal is contained in $\J_S^{20\lceil k/2\rceil}$, even when the spin cohomology dimension is not constant on $S_{\red}$.
\end{corollary}
\begin{proof}
Where the total jump $m$ is constant on $S_{\red}$, the cancelled block accounts for the entire reduced rank, so $(S,M)$ has zero reduction. Its entries are even, hence belong to $\J_S^2$. Proposition~\ref{prop:jumpnormal} gives $f^*\mathfrak p\subseteq\J_S^{2\lceil m/2\rceil}$, and the tenth-power identity gives the asserted bound there since $m\geq k$. Such open sets are dense on each connected component of the smooth reduction by upper semicontinuity. In a local split chart of $S$, membership in $\J_S^j$ amounts to vanishing of the holomorphic coefficients of odd monomials of degree less than $j$. The identity theorem extends the inclusion across the remaining jump loci. Theorem~\ref{thm:jump} supplies the other bound. This argument also applies to a purely odd base, for which the reduced rank is constant.
\end{proof}

\begin{corollary}\label{cor:parity}
If $r_L=r_R=0$ and the two spin structures have opposite parity, the source-free geometric measure vanishes identically. For equal spin parities it is locally, in a frame of its coefficient line, a unit times the tenth power of a Pfaffian.
\end{corollary}
\begin{proof}
For $h=0$, \eqref{eq:jumpnormal} reduces to the alternating matrix $S$, so the tensor with target $W$ is $(\det S)^5$ up to a unit (with the empty determinant equal to one). Since $m=h^0(L_L)+h^0(L_R)$ in the unramified case, opposite spin parities give odd $m$ and $\det S=0$. For even $m$, $\det S=\operatorname{Pf}(S)^2$.
\end{proof}

\begin{corollary}\label{cor:odd}
For unpunctured supercurves of genus $2\leq g\leq5$, the source-free geometric measure vanishes identically if either spin structure is odd. The same holds with NS punctures whenever the forgetful target is stable.
\end{corollary}
\begin{proof}
With either spin structure odd, Corollary~\ref{cor:uniformpf} gives vanishing in $\J^{20}$, whereas the unpunctured product has odd dimension $4g-4\leq16$. For NS markings use the pullback and insertion-line identification of \cite[Section 11.2]{D}.
\end{proof}

With one unramified odd spin structure and $2r>0$ Ramond points on the other side, only the balanced sector occurs. After forgetting NS markings the odd dimension is $4g-4+r$ for $g\geq2$. The bound $20$ in Corollary~\ref{cor:uniformpf} and the NS pullback of \cite[Sections 6 and 11.2]{D} give the following consequence.

\begin{corollary}\label{cor:mixedvanish}
Suppose one chiral spin structure is odd and unramified, and the other chiral curve has $2r>0$ Ramond punctures. If $g\geq2$ and $4g-4+r<20$, the source-free geometric measure vanishes identically.
\end{corollary}

\unnumberedheading{Acknowledgements}
M.C. and S.N. gratefully acknowledge partial financial support from the University of Bari Aldo Moro. M.C. also gratefully acknowledges support from the S\~ao Paulo Research Foundation (FAPESP) through its Visiting Researcher Programme, grant 2026/19401-5. He thanks the Universidade Estadual de Campinas (UNICAMP) for its warm hospitality, excellent working conditions and stimulating scientific environment during his visit. R.D.'s research was partially supported by NSF grant DMS--2401422, Geometry and Strings, and by NSF grant DMS--2244978, FRG: New Birational Invariants. Part of this work was done while the author was in residence at the Simons Laufer Math Sci Inst in Berkeley. That part of the work was supported also by NSF grant DMS--2424139.

\unnumberedheading{AI disclosure}
The mathematical ideas, constructions and proofs presented in this article are those of the authors. ChatGPT was used in preparing and revising drafts, refining the exposition and cross-checking calculations. Critical feedback from ChatGPT also helped identify and correct inaccuracies and simplify some of the proofs. The authors assume full responsibility for the mathematical content and the final text.


\begin{thebibliography}{99}
\bibitem{AFO} M. Aprodu, G. Farkas and A. Ortega, \emph{Minimal resolutions, Chow forms and Ulrich bundles on K3 surfaces}, J. Reine Angew. Math. \textbf{730} (2017), 225--249. \href{https://doi.org/10.1515/crelle-2014-0124}{DOI}.
\bibitem{Andre} Y. Andr\'e, \emph{On nef and semistable Hermitian lattices, and their behaviour under tensor product}, Tohoku Math. J. \textbf{63} (2011), 629--649. \href{https://doi.org/10.2748/tmj/1325886284}{DOI}.
\bibitem{D} R. Donagi, \emph{Spinor-Valued Measure on Punctured Supermoduli}, preprint, 2026, \href{https://arxiv.org/abs/2612.13909}{arXiv:2612.13909}.
\bibitem{DO23} R. Donagi and N. Ott, \emph{The bad locus in the moduli of super Riemann surfaces with Ramond punctures}, J. Geom. Phys. \textbf{186} (2023), 104765, \href{https://arxiv.org/abs/2208.02478}{arXiv:2208.02478}.
\bibitem{DO24} R. Donagi and N. Ott, \emph{A measure on the moduli space of super Riemann surfaces with Ramond punctures}, preprint, 2024 (revised 2026), \href{https://arxiv.org/abs/2410.12912v2}{arXiv:2410.12912v2}.
\bibitem{DP} E. D'Hoker and D. H. Phong, \emph{The super period matrix with Ramond punctures in the supergravity formulation}, Nuclear Phys. B \textbf{899} (2015), 772--809. \href{https://doi.org/10.1016/j.nuclphysb.2015.08.011}{DOI}.
\bibitem{FKP19} G. Felder, D. Kazhdan and A. Polishchuk, \emph{Regularity of the superstring supermeasure and the superperiod map}, Selecta Math. (N.S.) \textbf{28} (2022), article 17, \href{https://arxiv.org/abs/1905.12805}{arXiv:1905.12805}.
\bibitem{W} E. Witten, \emph{The super period matrix with Ramond punctures}, J. Geom. Phys. \textbf{92} (2015), 210--239. \href{https://doi.org/10.1016/j.geomphys.2015.02.017}{DOI}.
\bibitem{Wnotes} E. Witten, \emph{Notes on super Riemann surfaces and their moduli}, \href{https://arxiv.org/abs/1209.2459}{arXiv:1209.2459}.
\bibitem{OV} N. Ott and A. A. Voronov, \emph{The supermoduli space of genus zero super Riemann surfaces with Ramond punctures}, J. Geom. Phys. \textbf{185} (2023), 104726, \href{https://doi.org/10.1016/j.geomphys.2022.104726}{DOI}.
\bibitem{BHH} F. Balogh, J. Harnad and J. Hurtubise, \emph{Isotropic Grassmannians, Pl\"ucker and Cartan maps}, J. Math. Phys. \textbf{62} (2021), 021701, \href{https://doi.org/10.1063/5.0021269}{DOI}.
\bibitem{Ott26} N. Ott, \emph{A Direct Construction of Spinor-Valued Measures on Supermoduli with Ramond Punctures}, preprint, 2026, \href{https://arxiv.org/abs/2612.28049}{arXiv:2612.28049}.
\end{thebibliography}
\end{document}